\documentclass[11pt,a4paper]{amsart}[2000]

\let\oldmarginpar\marginpar
\renewcommand\marginpar[1]{\-\oldmarginpar[\raggedleft\footnotesize #1]%
{\raggedright\footnotesize #1}}

\usepackage{tikz-cd}
\usepackage{quiver}
\usepackage{amsmath}
\usepackage{amsthm}
\usepackage{xspace}
\usepackage[all,tips]{xy}
\usepackage{syntonly}

\usepackage{arydshln}
\usepackage{todo}
\usepackage{enumerate}
\usepackage{graphicx}
\usepackage{fancyhdr}
\usepackage{graphics}
\usepackage{setspace}
\usepackage[colorlinks=true,linkcolor=blue,citecolor=blue]{hyperref}

\theoremstyle{plain}
\newtheorem{thm}{Theorem}[section]
\newtheorem{cor}[thm]{Corollary}
\newtheorem{prop}[thm]{Proposition}
\newtheorem{lemma}[thm]{Lemma}

\theoremstyle{definition}
\newtheorem{rmk}[thm]{Remark}
\newtheorem{defn}[thm]{Definition}

\newtheorem{ex}[thm]{Example}

\newcommand{\C}{\mathbb{C}}

\newcommand{\Z}{\mathbb{Z}}

\newcommand{\Q}{\mathbb{Q}}
\newcommand{\F}{\mathbb{F}}

\newtheorem{thmx}{Theorem}

\title{On groups profinitely isomorphic to free groups}

\author{Daxun Wang}



\begin{document}

\begin{abstract}
We study finitely generated residually finite groups that have the same finite quotients as a nonabelian free group of finite rank. Such a group contains no ascending HNN-extension over a nontrivial finitely generated base. If it is finitely presented, then it is acylindrically hyperbolic and admits a nonascending HNN-splitting over a finitely generated base. If it is virtually compact special, then it is hyperbolic and has planar boundary exactly when it is free. If it is hyperbolic and has integral cohomological dimension two, then its boundary is nonplanar whenever the corresponding free group has rank two. We also consider doubles of finitely generated free groups along finitely generated subgroups. Using subgroup measures, we show that any such double with free profinite completion is itself free. Finally, we use one-endedness to show that every non-free hyperbolic parafree group of rank two has a virtually cyclic outer automorphism group.
\end{abstract}

\maketitle

\section{Introduction}

A pair of finitely generated groups $G$ and $H$ is said to be \textit{profinitely isomorphic} if
they share the same isomorphism types of finite quotient groups. It is known that being profinitely isomorphic is equivalent to having isomorphic profinite completions. A finitely generated residually finite group $G$ is \textit{profinitely rigid} if every finitely generated residually finite group profinitely isomorphic to $G$ is isomorphic to $G$. There are few groups known to be profinitely rigid, such as finitely generated abelian groups, finitely generated free metabelian groups \cite{Wy25}, and certain arithmetic lattices in $\mbox{PSL}(2,\C)$ \cite{BMRS20}. 

An open question of Remeslennikov asks whether free groups are profinitely rigid \cite[Question 15]{NRR79}, that is, whether every finitely generated residually finite group $G$ with $\widehat{G}\cong \widehat{F}_n$ must be isomorphic to $F_n$. Wilton gave a positive answer when $G$ is a limit group
\cite[Corollary D]{Wilton18}. Morales extended this result to residually
finite groups in the class $\mathcal{H}_{\mathrm{ab}}$ \cite[Theorem~11.1]{Mor24}. This is the smallest class containing all
finitely generated residually free groups and closed under finite
extensions, amalgamated free products over virtually abelian subgroups,
and HNN-extensions over virtually abelian subgroups \cite[Definition 1.3]{Mor24}. In this paper, we study how the condition $\widehat{G}\cong \widehat{F}_n$ constrains the subgroup structure, splittings, and geometry of $G$. Our first main result concerns splittings of $G$.
\begin{thmx}\label{thm: A}
\textit{
Let $G$ be a finitely generated, residually finite group such that $\widehat{G}\cong \widehat{F}_n$ ($n\geq 2$). Then the following hold:
\begin{enumerate}
    \item $G$ contains no subgroup isomorphic to an ascending HNN-extension over a nontrivial finitely generated base group.
    \item If, in addition, $G$ is finitely presented, then $G$ is acylindrically hyperbolic and splits as a nonascending HNN-extension over a nontrivial finitely generated base group.
\end{enumerate}}
\end{thmx}
Theorem \ref{thm: A} imposes restrictions on the possible HNN-splittings of $G$. We next turn to free amalgamated products and ask whether their structure allows us to detect freeness from the profinite completion. Consider the double
$D=F\ast_{H=\overline H}\overline F$ of a finitely generated
free group $F$ along a finitely generated subgroup $H$. If $F=H\ast A$, then $D\cong H\ast A\ast\overline{A}$, so the double is free. This leads us to ask: must $H$ be a free factor of $F$ whenever $D$ is profinitely
isomorphic to a free group?

For malnormal $H$, Morales asked whether $\widehat{D}\cong\widehat S$ implies $D\cong S$ when $S$ is either a free group or a closed hyperbolic surface group \cite[Question 1.4]{Mor24}. Our next theorem answers Morales's question for every finitely generated subgroup $H\leq F$. In the free group case, we use a probabilistic method based on the subgroup measures studied in \cite{Singh26} to show that $H$ must be a free factor of $F$, and hence that $D$ is free. In the surface case, the conclusion $D\cong S$ already follows from the work of Jaikin-Zapirain and Morales \cite[Theorem C and Section 1.4]{JZM25} for every finitely generated $H\leq F$. In this paper, we provide a different proof. By counting compatible pairs of homomorphisms to $\F_2$ and using mod-$2$ cohomology, we show that $\widehat{D}\cong\widehat S$ forces $H$ to be infinite cyclic. The conclusion then follows from Wilton's result for cyclic doubles \cite[proof of Corollary 4]{Wilton21}.

\begin{thmx}\label{thm: B}
\textit{Let $F$ be a finitely generated free group, let $H\leq F$ be a finitely generated subgroup and let $D=F\ast_{H=\overline{H}}\overline{F}$ be the double of $F$ along $H$. 
\begin{enumerate}
\item Let $F_n$ be a free group of rank $n$. If $\widehat{D}\cong\widehat{F}_n$, then $H$ is a free factor of $F$ and $D\cong F_n$.
\item Let $\Sigma$ be a closed hyperbolic surface and let
$S=\pi_1(\Sigma)$. If $\widehat{D}\cong\widehat{S}$,
then $H$ is infinite cyclic and $D\cong S$.
\end{enumerate}}
\end{thmx}

Notice that Theorem \ref{thm: A} shows that $G$ is acylindrically hyperbolic
whenever it is finitely presented. Even without finite presentability,
$G$ shares a further property with hyperbolic groups. It contains
no Baumslag-Solitar subgroup. Indeed, every Baumslag-Solitar group either is an ascending HNN-extension of $\Z$ or contains a copy of $\Z^2$ \cite[Proposition~7.11]{Lev15}, and $\Z^2$ is itself an ascending HNN-extension of $\Z$ induced by the identity. Although it remains open whether hyperbolicity is a profinite invariant among finitely presented residually finite groups, these observations motivate a special case of Remeslennikov's question. Must a residually finite hyperbolic group that is profinitely isomorphic to a free group itself be free? The Gromov boundary $\partial G$ encodes important geometric and algebraic information about a hyperbolic group and provides a natural tool to approach this question. Our next theorem investigates how the profinite hypothesis constrains the topology of $\partial G$.
\begin{thmx}\label{thm: C}
\textit{Let $G$ be a group such that $\widehat{G}\cong \widehat{F}_n$ ($n\geq 2$).
\begin{enumerate}
    \item If $G$ is virtually compact special, then $G$ is hyperbolic, and $\partial G$ is planar if and only if $G\cong F_n$.
    \item If $n=2$ and $G$ is residually finite hyperbolic with $\mbox{cd}_{\Z}(G)=2$, then $\partial G$ is nonplanar.
\end{enumerate}}
\end{thmx}

Let $\mathcal{C}$ be the class of residually finite hyperbolic groups with planar Gromov boundary. By Theorem \ref{thm: C}(2) and the
Stallings-Swan theorem, $F_2$ is profinitely rigid among the groups in $\mathcal{C}$ of integral cohomological dimension at most two.
By Theorem \ref{thm: C}(1), every $F_n$ with $n\geq 2$ is profinitely rigid in the virtually compact special subclass of $\mathcal{C}$. This subclass includes the one-relator groups with negative immersions and planar boundary, since one-relator groups with negative immersions are hyperbolic and virtually compact special by \cite[Theorem 7.2]{Linton25}.

The rank two case of Theorem \ref{thm: C} prompts us to consider how the rank of the free group affects Remeslennikov’s question. A free product argument shows that if $F_n$ is profinitely rigid, then so is $F_m$ for every $m<n$ (see Proposition \ref{prop: lower rank}). However, the converse remains open in general. Beyond being the smallest rank in which the question remains open, $F_2$ is a particularly special case. It is well-known that every finitely generated non-free parafree group of rank two is one-ended (see Corollary \ref{cor: one end} for a proof). By \cite[Theorem~1.1]{JZ23}, every finitely generated residually finite group profinitely isomorphic to $F_2$ is parafree of rank two.
Thus, any counterexample to Remeslennikov's question in rank two
must be one-ended. For any non-free hyperbolic parafree
group $G$ of rank two, this one-endedness observation allows us to use the canonical cyclic JSJ decomposition to study its outer automorphism group. This yields the following theorem.
\begin{thmx}\label{thm: D}
\textit{Let $G$ be a non-free, hyperbolic, parafree group of rank two. Then $Out(G)$ is virtually cyclic.}
\end{thmx}

In particular, $F_2$ is profinitely rigid among residually finite hyperbolic groups whose outer automorphism group is not virtually cyclic.

The paper is organized as follows. Section \ref{section: preliminaries} recalls the definitions and preliminary results used throughout the paper. In Section \ref{section: HNN}, we study HNN-extension subgroups and splittings and prove Theorem \ref{thm: A}. Section \ref{section: ranks} examines the profinite rigidity of free groups of different ranks. Section \ref{section: double} develops the probability argument and proves the double theorem. In Section \ref{section: VCS and one-relator group}, we study the Gromov boundaries of virtually
compact special groups and give applications to one-relator groups. Finally, Section \ref{section: rank two} focuses on the rank two case, investigating ends, JSJ decompositions, outer automorphism groups, and Gromov boundaries.

\subsection*{Acknowledgements}
The author would like to thank Ismael Morales for his careful reading of the manuscript and for his many helpful comments and suggestions. The author is supported by the National Natural Science Foundation of China (Grant No. 12501027).

\subsection*{AI disclosure}
The author used ChatGPT to find references, check the proofs, and edit the language. The author takes full responsibility for the content of the paper.

\section{Preliminaries}\label{section: preliminaries}
In this section, we recall some basic definitions and facts that we
will use throughout the paper.

\subsection{Profinite and pro-\textit{p} completions} 
We recall the definition of a profinite group and the construction of
the profinite completion of a discrete group. For further details, see \cite{Wilkes24}.
\begin{defn}
A group $G$ is \textit{residually finite} if, for every nontrivial element $g\in G$, there exists a normal subgroup $N\trianglelefteq G$ such that $g\notin N$ and $G/N$ is finite. For a fixed prime $p$,
we say that $G$ is \emph{residually-$p$} if $N$ can always be chosen so that $G/N$ is a finite $p$-group.
\end{defn}

\begin{defn}
Let $G$ be a group. The \textit{profinite completion} of $G$ is the inverse limit
of its finite quotients
$$
\widehat{G}=\varprojlim_{\substack{N\trianglelefteq_f G}} G/N,
$$
where each quotient carries the discrete topology. For a prime $p$,
restricting this inverse limit to the quotients $G/N$ that are finite
$p$-groups gives the \textit{pro-$p$ completion $G^{\widehat{p}}$}.
\end{defn}

There are natural homomorphisms $\iota\colon G\to\widehat{G}$ and
$\iota_p\colon G\to G^{\widehat{p}}$ that send each element to its images in
the corresponding quotients and have dense image. If $G$ is residually
finite, then $\iota$ is injective, so $G$ embeds as a dense subgroup of
$\widehat{G}$. Similarly, if $G$ is residually-$p$, then $\iota_p$ embeds
$G$ as a dense subgroup of $G^{\widehat{p}}$.

A topological group $\Gamma$ is \textit{profinite} if it is
topologically isomorphic to an inverse limit of finite discrete groups. For a prime $p$, we call $\Gamma$ a \textit{pro-$p$ group} if these groups can all be chosen to be finite $p$-groups.

For a discrete group $G$, we write $d(G)$ for the least cardinality of a generating set of $G$. For a profinite group $\Gamma$, we write $d(\Gamma)$ for the least cardinality of a subset that generates a dense subgroup of $\Gamma$.

\noindent\textbf{Universal property.} For every profinite group $\Gamma$, any homomorphism $f :G\to \Gamma$ factors uniquely through $\iota$ via a continuous homomorphism $\widehat{f}: \widehat{G}\to \Gamma$, i.e. $\widehat{f}\circ\iota=f$. The pro-$p$ completion satisfies the analogous universal property. For every pro-$p$ group $\Gamma$ and every homomorphism $f: G\to \Gamma$, there is a unique continuous homomorphism $\widehat{f}_p: G^{\widehat{p}}\to \Gamma$ such that
$\widehat{f}_p\circ\iota_p=f$.

Following \cite[Remark 1.3.4]{Wilkes24}, when $\Gamma$ is profinite and $Q$ is finite, we write $\operatorname{Hom}(\Gamma,Q)$ for the set of continuous homomorphisms from $\Gamma$ to $Q$, where $Q$ carries the discrete topology.

\subsection{Cohomology of groups}
In this subsection, we recall the cohomology of discrete groups and profinite groups. We begin with the definition of goodness introduced by Serre in \cite[I.2.6]{Serre97}.
\begin{defn}
Let $G$ be a group. The group $G$ is called \textit{good} if the homomorphism
$$H^n(\widehat{G},M)\rightarrow H^n(G, M)$$
induced by the canonical homomorphism $G\to \widehat{G}$ is an isomorphism for all $n$ and every finite $G$-module $M$. 
\end{defn}

\begin{defn}
Let $G$ be a discrete group and let $R\in\{\Z,\Q\}$.
The \textit{cohomological dimension of $G$ over $R$} is
$$\mbox{cd}_R(G) =\sup\{\,n\geq 0 \ |\  H^n(G;M)\ne 0 \text{ for some } R[G]\text{-module }M\,\}. $$
\end{defn}

Let $\Gamma$ be a profinite group. We consider discrete torsion $\Gamma$-modules: torsion abelian groups equipped with the discrete
topology and a continuous action of $\Gamma$ by automorphisms. In such a module $M$, every element has finite order, although $M$ may be infinite.

Let $M$ be such a module and let $p$ be a prime. Following
\cite[Section~6.1.1]{Wilkes24}, define
$$M_p=\{m\in M\ |\ \text{the order of }m\text{ is a power of }p\}.$$
This is a $\Gamma$-submodule of $M$, called its \textit{$p$-primary
component}. We say that $M$ is \textit{$p$-primary} if $M=M_p$.
Thus, every element of a $p$-primary module has order a power of $p$, although these orders need not have a common bound. In particular, a finite $p$-primary $\Gamma$-module is a finite abelian $p$-group equipped with a continuous $\Gamma$-action.

Since $M$ is a torsion abelian group, there is a decomposition of $\Gamma$-modules
$$M=\bigoplus_{p\text{ prime}}M_p.$$
Correspondingly, \cite[Proposition~6.3.16]{Wilkes24} gives
$$H^n(\Gamma,M)\cong
\bigoplus_{p\text{ prime}}H^n(\Gamma,M_p).$$
When $\Gamma$ is profinite, $H^n(\Gamma,M)$ denotes continuous group cohomology, defined using continuous cochains $\Gamma^n\to M$.
This decomposition allows us to study cohomological dimension one prime at a time.

\begin{defn}[{\cite[Definition~6.3.17]{Wilkes24}}]\label{def: profinite cohomology}
Let $\Gamma$ be a profinite group. We define the \textit{cohomological dimension of $G$} to be
$$\mbox{cd}(\Gamma)=\sup\bigl\{n\geq 0 \ |\  H^n(\Gamma,M)\neq 0 \text{ for some finite $\Gamma$-module }M \bigr\}. $$
Let $p$ be a prime. The \textit{$p$-cohomological dimension} of $\Gamma$ is
$$\mbox{cd}_p(\Gamma)=\sup\bigl\{n\geq 0 \ |\  H^n(\Gamma,M)\neq 0 \text{ for some finite $p$-primary $\Gamma$-module }M \bigr\}. $$
If these degrees are unbounded, we write
$\mbox{cd}_p(\Gamma)=\infty$.
\end{defn}

Definition \ref{def: profinite cohomology} above uses only finite coefficient modules. As explained immediately after \cite[Definition~6.3.17]{Wilkes24}, this suffices because every discrete torsion $\Gamma$-module is a direct limit of its finite $\Gamma$-submodules, and continuous cohomology commutes with these direct limits. The same argument applies to discrete $p$-primary $\Gamma$-modules as well.

The primary decomposition above relates the two dimensions. Specifically, \cite[Proposition 6.3.18]{Wilkes24} states that
$$ \mbox{cd}(\Gamma)=\sup_{p\text{ prime}}\mbox{cd}_p(\Gamma).$$
Thus the cohomological dimension of $\Gamma$ is determined by its $p$-cohomological dimensions as $p$ ranges over all primes.

\subsection{Parafree groups}
We recall Baumslag's definition of parafree groups in terms of the
lower central series. For further details, see \cite{Baumslag05}.

The lower central series of a group $G$ is defined by
$\gamma_1(G)=G$ and $\gamma_{k+1}(G)=[\gamma_k(G),G]$ for $k\geq 1$.
We say that $G$ is \emph{residually nilpotent} if $\bigcap_{k=1}^{\infty}\gamma_k(G)=\{1\}$. Equivalently, given any nontrivial element $g\in G$, there exists a normal subgroup $N$ of $G$ such that $g\not\in N$ with $G/N$ nilpotent.

\begin{defn}
A group $G$ is \textit{parafree} if it is residually nilpotent and there is a free group $F$ such that
$$
G/\gamma_k(G)\cong F/\gamma_k(F)
\qquad\text{for every } k\geq 1.
$$
We say that $G$ is \textit{parafree of rank $n$} if $F$ can be taken to
be the free group of rank $n$. 
\end{defn}
Since $\gamma_2(G)=[G,G]$, the rank of a parafree group is the rank of its abelianization. In particular, a parafree group of rank $n$ has $G^{ab}\cong\Z^n$ and may require more than $n$ generators.
\subsection{Graph of groups}
We recall the basic notions of Bass--Serre theory (see \cite{Serre80} for details) and discuss when a graph of groups is profinitely efficient (see \cite[Section 8.2]{Wilkes24} for details).
\begin{defn}
A \textit{graph of groups $(\mathcal{G},X)$} comprises:
\begin{enumerate}
    \item a connected graph $X$;
    \item a group $G_x$ for each $x\in X$, with $G_e=G_{\overline{e}}$ for each $e\in E(X)$; and
    \item an injective homomorphism $\partial_e: G_e\to G_{t(e)}$ for each $e\in E(X)$.
\end{enumerate}
\end{defn}
Here, for each oriented edge $e\in E(X)$, $\overline{e}$ denotes the same edge with the opposite orientation, and $t(e)$ denotes the terminal vertex of $e$. We say a graph of groups $(\mathcal{G},X)$ is \textit{finite} if $X$ has finitely many vertices and edges.

Let $(\mathcal{G},X)$ be a graph of groups and let $Y$ be a maximal
subtree of $X$. The \textit{fundamental group $\pi_1(\mathcal{G},X)$ of the graph of groups} is generated by the vertex groups $G_v$, for $v\in V(X)$,
and symbols $t_e$, for $e\in E(X)$. In addition to the relations in
the vertex groups, we impose the relations:
\begin{enumerate}
    \item $t_{\overline e} = t_e^{-1}$ for $e\in E(X)$;
    \item $t_e\partial_{\overline e}(g)t_e^{-1} = \partial_e(g)$ for $e\in E(X),\ g\in G_e$; and 
    \item $t_e= 1$ for $e\in E(Y)$.
\end{enumerate}
The isomorphism type of $\pi_1(\mathcal{G},X)$ is independent of the choice of $Y$. We note that the vertex groups embed naturally in $\pi_1(\mathcal{G},X)$, and $\pi_1(\mathcal{G},X)$ acts without inversions on a tree $T$, called the \textit{Bass--Serre tree}, with quotient graph $X$. The stabilizer of each vertex or edge of $T$ is conjugate to the image of the corresponding vertex or edge group. Conversely, if a group $G$ acts without inversions on a tree $T$, then $G$ is isomorphic to the fundamental group of the graph of groups over $T/G$ obtained from the vertex and edge stabilizers.

\begin{defn}
A graph of groups $(\mathcal{G}, X)$ is \textit{efficient} if and only if:
\begin{enumerate}
    \item $G=\pi_1(\mathcal{G},X)$ is residually finite;
    \item each vertex and edge group $G_x$ is separable in $G$; and
    \item $G$ induces the full profinite topology on each $G_x$ for $x\in X$.
\end{enumerate}
\end{defn}

To prove that a graph of groups is efficient, one must show, among
other things, that its fundamental group induces the full profinite
topology on each vertex and edge group. The following proposition
shows that, for a finite graph of groups, it suffices to check this
topology condition on the edge groups.

\begin{prop}\label{prop: vertex full topology}
Let $G = \pi_1(\mathcal{G}, X)$ be the fundamental group of a finite graph of groups. If $G$ induces the full profinite topology on every edge subgroup, then $G$ induces the full profinite topology on every vertex subgroup.
\end{prop}
\begin{proof}
Let $Y\subseteq X$ be a maximal subtree. Then $G$ admits a standard presentation that is generated by the vertex groups $G_v, v\in V(X)$ and stable letters $t_e,e\in E(X)$ with $t_{e}^{-1}=t_{\overline{e}}$ and $t_e=1$ if $e\in E(Y)$, subject to the relations inside each $G_v$ and $t_e\partial_e(g)t_{e}^{-1}=\partial_{\overline{e}}(g)$ for all $e\in E(X)$ and $\forall g\in G_e$. Let $v$ be a vertex and let $N\trianglelefteq_f G_v$ be a finite index normal subgroup. To show that $G$ induces full profinite topology on $G_v$, it suffices to show that there exists a finite index normal subgroup $K\trianglelefteq_fG$ such that $K\cap G_v\leq N$.

For each $w\in V(X)$, let $E_w=\{e\in E(X)\ | \ t(e)=w\}$ be the star of $w$. Since $(\mathcal{G},X)$ is finite, $|E_w|<\infty$. For $e\in E_v$, we know that $N\cap \partial_e(G_e)\trianglelefteq_f \partial_e(G_e)$. Since $G$ induces the full profinite topology on $\partial_e(G_e)$, there exists a finite index normal subgroup $L_e\trianglelefteq_f G$ such that $L_e\cap \partial_e(G_e)\leq N\cap \partial_e(G_e)$. Define $L=\cap_{e\in E_v}L_e$ (if $E_v$ is empty, define $L=G$). Since $|E_v|<\infty$, $L\trianglelefteq_fG$ is a finite index normal subgroup. Moreover, for $e\in E_v$, $L\cap \partial_e(G_e)\subseteq N\cap \partial_e(G_e)$.

For each $w\in V(X)$, define a finite index normal subgroup $M_w\trianglelefteq_f G_w$ by
$$M_w =
\begin{cases}
L\cap G_w & \mbox{if}\ w\neq v \\
L\cap G_v\cap N & \mbox{if} \ w=v 
\end{cases} $$
For any $f\in E_w$, we compute the intersection between $M_w$ and its incident edge groups. There are two cases:
\begin{enumerate}
    \item If $w\neq v$, then $M_w\cap \partial_f(G_f)=L\cap G_w\cap \partial_f(G_f)=L\cap \partial_f(G_f)$.
    \item  If $w=v$, then $f\in E_v$. It follows that $M_w\cap \partial_f(G_f)=L\cap G_v\cap N\cap \partial_f(G_f)=L\cap \partial_f(G_f)$ by the above argument.
\end{enumerate}
This shows that, for every $e\in E(X)$, $\partial_e^{-1}(M_{t(e)}\cap \partial_e(G_e))=\partial_e^{-1}(L\cap \partial_e(G_e))$. Moreover, since $L$ is normal in $G$, conjugation by $t_e$ preserves $L$. Thus, for any $g\in G_e$, we have $\partial_e(g)\in L\iff \partial_{\overline{e}}(g)\in L$. Thus, we can define a finite index normal subgroup  $M_e\trianglelefteq_f G_e$ as $M_e= \partial_e^{-1}(M_{t(e)}\cap \partial_e(G_e))$. The edge relation and the normality of $L$ give
$$\partial_e^{-1}(M_{t(e)}\cap \partial_e(G_e))=\partial_e^{-1}(L\cap \partial_e(G_e))=\partial_{\overline{e}}^{-1}(L\cap \partial_{\overline{e}}(G_{\overline{e}}))=\partial_{\overline{e}}^{-1}(M_{t(\overline{e})}\cap \partial_{\overline{e}}(G_{\overline{e}}))$$
In particular, $M_e=M_{\overline{e}}$ for every $e\in E(X)$. Then the induced maps 
$$\overline{\partial}_e: G_e/M_e \to G_{t(e)}/M_{t(e)}, \ \overline{\partial}_{\overline{e}}: G_{\overline{e}}/M_{\overline{e}} \to G_{t(\overline{e})}/M_{t(\overline{e})}$$
are well-defined monomorphisms of finite groups. Then we can define a new graph of finite groups $(\overline{\mathcal{G}}, X)$ consisting of vertex groups $\overline{G}_v=G_v/M_v, v\in V(X)$, edge groups $\overline{G}_e=G_e/M_e$ with $\overline{G}_e=\overline{G}_{\overline{e}}$, together with monomorphisms $\overline{\partial}_e: \overline{G}_e\to \overline{G}_{t(e)}$ and $\overline{\partial}_{\overline{e}}: \overline{G}_e\to \overline{G}_{t(\overline{e})}$.

Let $\Delta=\pi_1(\overline{\mathcal{G}}, X)$ be the fundamental group that is generated by the vertex groups $\overline{G}_v, v\in V(X)$ and stable letters $\overline{t}_e,e\in E(X)$ with $\overline{t}_{e}^{-1}=\overline{t}_{\overline{e}}$ and $\overline{t}_e=1$ if $e\in E(Y)$, subject to the relations inside each $\overline{G}_v$ and $\overline{t}_e\overline{\partial}_e(gM_e)\overline{t}_{e}^{-1}=\overline{\partial}_{\overline{e}}(gM_e)$ for $\forall e\in E(X)$ and $\forall gM_e\in \overline{G}_e$. There is a surjective homomorphism $\phi: G \twoheadrightarrow \Delta$ given by $g\mapsto gM_w$ for $g\in G_w$ and $t_e\mapsto \overline{t}_e$ for $e\in E(X)$. Indeed, we notice that the edge relations are preserved under the homomorphism $\phi$:
$$\phi(t_e)\phi(\partial_e(g))\phi(t_e)^{-1} =\overline{t}_e(\partial_e(g)M_{t(e)})\overline{t}_e^{-1} =\overline{t}_e\overline{\partial}_e(gM_e)\overline{t}_e^{-1}$$
$$=\overline{\partial}_{\overline{e}}(gM_e)=\partial_{\overline{e}}(g)M_{t(\overline{e})}=\phi(\partial_{\overline{e}}(g))$$
Therefore, $\phi$ is a well-defined surjective homomorphism.

Notice that $\Delta$ is the fundamental group of a finite graph of finite groups, then it is virtually free and hence residually finite. Since $\overline{G}_v$ embeds into $\Delta$ as a finite subgroup, there exists a finite index normal subgroup $\overline{K}\trianglelefteq_f \Delta$ such that $\overline{K}\cap \overline{G}_v=\{1\}$. Define $K=\phi^{-1}(\overline{K})$. Then $K\trianglelefteq_f G$ is a finite index normal subgroup satisfying $K\cap G_v=\mbox{Ker}(\phi|_{G_v})=M_v=L\cap G_v\cap N\leq N$. This completes the proof.
\end{proof}

One application of efficiency is that a graph of groups decomposition
passes to the profinite completion. Let $(\mathcal G,X)$ be an efficient
finite graph of groups with fundamental group $\pi_1(\mathcal G,X)$. By
\cite[Theorem 8.3.16]{Wilkes24}, the profinite completion $\widehat{\pi_1(\mathcal G,X)}$ is the profinite fundamental group of the graph obtained by completing each
vertex and edge group and extending the edge maps to their profinite completions.
In particular, every vertex and edge group $G_x$ induces an
embedding $\widehat{G_x}\hookrightarrow\widehat{\pi_1(\mathcal G,X)}$ (see \cite[Section 8.3]{Wilkes24} for details).

\subsection{Virtual retraction}
\begin{defn}
A subgroup $H$ of a group $G$ is called a \textit{retract} if there is a homomorphism
$r: G\to H$ which restricts to the identity map on $H$. The map $r$ is called a \textit{retraction} of $G$ onto $H$.
\end{defn}

\begin{defn}
Let $G$ be a group, and let $H$ be a subgroup of $G$. We will say that $H$ is a \textit{virtual retract} of $G$, denoted $H\leq_{vr} G$, if there exists a subgroup $K\leq G$ such that $|G : K|<\infty$, $H \subseteq K$ and $H$ is a retract of $K$. We will say that $G$ has \textit{property (VRC) (virtual retractions onto cyclic subgroups)} if every cyclic subgroup of $G$ is a virtual retract.
\end{defn}

\begin{prop}\label{prop: efficient hierarchy}
Let $G$ be a group that has (VRC) and $G=\pi_1(\mathcal{G},X)$ where $(\mathcal{G},X)$ is a finite graph of groups with cyclic edge groups. Then the graph of groups $(\mathcal{G},X)$ of $G$ is efficient.
\end{prop}
\begin{proof}
Residual finiteness of $G$ follows from \cite[Lemma 2.3]{Min21}.

For condition (2), we notice that each edge group is separable in $G$ by \cite[Lemma 2.2]{Min21}. This implies that each vertex group is separable in $G$ by \cite[Corollary 6.6]{JA26}.

For condition (3), by Proposition \ref{prop: vertex full topology}, it suffices to show that $G$ induces full profinite topology on each edge subgroup $G_e$. Let $K\leq G_e$ be a finite index subgroup. Since $G$ has (VRC), there is a finite index subgroup $U\leq_f G$ containing $G_e$, and a retraction $r: U\to G_e$ such that $r|_{G_e}=\mbox{id}_{G_e}$. Let $V=r^{-1}(K)$. Since $r$ is surjective, we have $[G:V]=[G:U][U:V]=[G:U][G_e:K]<\infty$. Moreover, we have $V\cap G_e=K$. Therefore, $G$ induces full profinite topology on $G_e$. 
\end{proof}

\section{HNN-extensions}\label{section: HNN}
In this section, we use the first $\ell^2$-Betti number to study which HNN-extensions can occur as subgroups of a finitely generated residually finite group $G$ with $\widehat{G}\cong\widehat{F}_n$, where $n\geq 2$. If $G$ is also finitely presented, we show that it is acylindrically hyperbolic and admits a nonascending HNN-splitting.
\subsection{Ascending HNN-extension}
The general definition of $\ell^2$-Betti numbers involves some analytic machinery. For residually finite groups of type
$\mathrm{FP}_{n+1}(\mathbb Q)$, we use the following theorem of Lück (Theorem \ref{thm: def of l^2}) as a working definition of the $n$-th $\ell^2$-Betti number.

Let $b_n(H)=\dim_{\Q}H_n(H, \Q)$ be the ordinary $n$-th rational Betti number of a group $H$. Recall that $G$ is of \textit{type $\mathrm{FP}_{n+1}(\Q)$} if the
trivial $\Q[G]$-module $\Q$ admits a projective resolution
$$\cdots \longrightarrow P_{n+1} \longrightarrow P_n\longrightarrow \cdots \longrightarrow P_0 \longrightarrow \Q \longrightarrow 0$$
in which $P_0,\dots,P_{n+1}$ are finitely generated as $\Q[G]$-modules \cite[Definition 8.1]{Mor24}.

\begin{thm}[L\"{u}ck approximation theorem \cite{Luck94}]\label{thm: def of l^2}
Let $G$ be a residually finite group of type $\mathrm{FP}_{n+1}(\Q)$. Let
$G=G_0\geq G_1\geq G_2\geq\cdots$ be a chain of finite index normal subgroups of $G$ such that $\bigcap_{i\geq 0}^{\infty}G_i=\{1\}$. Then the $\ell^2$-Betti number satisfies
$$b_n^{(2)}(G) =\lim_{i\to\infty}\frac{b_n(G_i)}{[G:G_i]}$$
In particular, the limit exists and is independent of the choice
of chain.
\end{thm}

Suppose that $G$ admits a finite classifying space $X=K(G,1)$,
and let $c_n(X)$ denote the number of $n$-cells of $X$. The \textit{Euler characteristic} of $G$ is
$$\chi(G)=\chi(X)=\sum_{n\geq 0}(-1)^n c_n(X)$$
By \cite[Theorem 1.35(2)]{Luck02}, we have
$$\chi(G)=\sum_{n\geq 0}(-1)^n b_n(G)=\sum_{n\geq 0}(-1)^n b_n^{(2)}(G)$$

\begin{prop}\cite{Luck02}\label{prop: first l2 Betti number}
Let $G$ be a finitely generated
group. Then the following conditions hold:
\begin{enumerate}
    \item If $G$ is nontrivial, then $b_1^{(2)}(G)\leq d(G)-1$.
    \item If $H$ is a finite index subgroup, then $b_1^{(2)}(H)=[G:H]\cdot b_1^{(2)}(G)$.
\end{enumerate}
\end{prop}

\begin{thm}\label{thm: subgroup of G}
Let $G$ be a finitely generated residually finite group such that $\widehat{G}\cong \widehat{F}_n$. Then the following conditions hold:
\begin{enumerate}
    \item Every finitely generated noncyclic subgroup $H\leq G$ satisfies $b_1^{(2)}(H)\geq 1$.
    \item Every nontrivial finitely generated normal subgroup of such an $H$ has finite index.
\end{enumerate}
\end{thm}
\begin{proof}
Fix a prime $p$. Since $G$ and $F_n$ have isomorphic profinite completions, they have isomorphic pro-$p$ completions, i.e. $G^{\widehat{p}}\cong F_n^{\widehat{p}}$. Moreover, by \cite[Theorem 1.1]{JZ23}, $G$ is residually-$p$. Then we have an embedding $G\hookrightarrow G^{\widehat{p}}\cong F_n^{\widehat{p}}$. Let $H\leq G$ be a noncyclic subgroup with $m$ generators. Denote the closure of $H$ in $G^{\widehat{p}}$ by $\overline{H}$. Notice that pro-$p$ completions respect free products by their universal property (see \cite[Remark 8.3.3, Corollary 8.3.5]{Wilkes24}), then we have $G^{\widehat{p}}\cong F_n^{\widehat{p}}$ is a free pro-$p$ group. By \cite[Theorem 2.5.24]{Wilkes24}, $\overline{H}$ is a free pro-$p$ group. In addition, $\overline{H}$ is topologically generated by the $m$ generators of $H$. This shows that $0 \leq s=d(\overline{H})\leq m$. Consequently, we have $\overline{H}\cong F_{s}^{\widehat{p}}$. If $s=0$, then $H=1$. If $s=1$, then $\overline{H}=\Z_p$. This implies that $H$ is abelian and hence amenable. By \cite[Theorem 4.1]{Mor24}, we have $H$ is cyclic. Therefore, $s\geq 2$. By \cite[Proposition 7.5]{BR15}, we have $b_1^{(2)}(H)\geq b_1^{(2)}(F_s)=s-1\geq 1$.

Now let $1\neq N\trianglelefteq H$ be a finitely generated normal subgroup. Then $b_1^{(2)}(N)\leq d(N)-1<\infty$. Since $G$ embeds into a free pro-$p$ group, $G$ is torsion-free. So $N$ is infinite. If $[H:N]=\infty$, we have a short exact sequence $1\to N\to H\to H/N\to 1$, where both $N$ and $H/N$ are infinite. By \cite[Theorem 7.4]{BR15}, we have $b_1^{(2)}(H)=0$, contradicting part (1). Therefore, $[H:N]<\infty$.
\end{proof}

\begin{cor}\label{cor: no HNN}
Let $G$ be a finitely generated residually finite group such that $\widehat{G}\cong \widehat{F}_n$. Then $G$ contains no subgroup isomorphic to an ascending HNN-extension over a nontrivial finitely generated base group.
\end{cor}
\begin{proof}
Suppose that $G$ contains a subgroup $H$ isomorphic to an ascending HNN-extension over a nontrivial finitely generated base subgroup, i.e.  $H\cong \langle A, t\ |\ t^{-1}at=\phi(a), a\in A\rangle$, where $A$ is finitely generated and $\phi:A\hookrightarrow A$ is an embedding. The HNN-extension structure gives us an epimorphism $\psi: H\twoheadrightarrow \Z$ given by $a\mapsto 0, \forall a\in A$ and $t\mapsto 1$. The subgroup $H$ is noncyclic, since the epimorphism $\psi$ onto $\Z$ has the nontrivial subgroup $A$ in its kernel. For each $m\geq 1$, define $H_m=\psi^{-1}(m\Z)$. Since $\psi$ is surjective, we have $[H:H_m]=m$. For $0\leq i<m$, let $A_i=t^iAt^{-i}\leq H
_m$. One can show that $H_m=\langle A_0, A_1, \dots, A_{m-1}, t^m\rangle=\langle A, t^m\rangle$. Therefore, we have $d(H_m)\leq d(A)+1$. By Proposition \ref{prop: first l2 Betti number}, we have
$$m\cdot b_1^{(2)}(H)=b_1^{(2)}(H_m)\leq d(H_m)-1 \leq d(A)$$
This implies that $0\leq b_1^{(2)}(H)\leq \frac{d(A)}{m}$. Letting $m\rightarrow \infty$ gives us $b_1^{(2)}(H)=0$. This contradicts Theorem \ref{thm: subgroup of G}.
\end{proof}

\begin{ex}\label{ex: no HNN}
We provide some examples of finitely generated residually finite groups that are not profinitely isomorphic to a free group.
\begin{enumerate}
    \item{Finite-volume hyperbolic 3-manifold groups}. Let $M$ be a complete finite-volume hyperbolic 3-manifold. By virtual fibering, $\pi_1(M)$ has a finite-index subgroup of the form $\pi_1(S)\rtimes\Z$, where $S$ is a compact surface of negative Euler characteristic. This subgroup is an ascending HNN-extension with nontrivial finitely generated base $\pi_1(S)$, so Corollary \ref{cor: no HNN} applies. The virtual fibering result covers both closed and cusped manifolds.
    \item{Hyperbolic surface-by-free groups.} In \cite{FM02}, Farb and Mosher constructed word-hyperbolic groups of the form $\pi_1(S)\rtimes F_k$, with $S$ a closed hyperbolic surface, by taking sufficiently high powers of independent pseudo-Anosov mapping classes. The surface kernel is nontrivial, finitely generated, and normal of infinite index, so part (2) of Theorem \ref{thm: subgroup of G} applies. One can show that these groups are residually finite.
\end{enumerate}
\end{ex}


\subsection{Acylindrical hyperbolicity}

\begin{lemma}\label{lem: finite index subgroup}
Let $G$ be a group such that $\widehat{G}\cong \widehat{F}_n$. Suppose that $H\leq_f G$ and $[G:H]=m$. Then $\widehat{H}\cong \widehat{F}_{1+m(n-1)}$. 
\end{lemma}

\begin{proof}
First, we notice that the profinite topology of $G$ induces full profinite topology on every finite index subgroup of $G$. Thus, we have $\widehat{H}\cong \overline{H}\hookrightarrow \widehat{G}$. Since $[G:H]=m$, by \cite[Theorem 1.3.20]{Wilkes24}, we have $[\widehat{G}:\overline{H}]=[G:H]=m$. Let $\phi: \widehat{G} \rightarrow \widehat{F}_n$ be an isomorphism. Then $\phi(\overline{H})$ is an open subgroup of $\widehat{F}_n$. Moreover, by \cite[Theorem 1.3.20]{Wilkes24} again, we have $[\widehat{F}_n: \phi(\overline{H})]=[F_n: F_n\cap \phi(\overline{H})]=m$. By the Nielsen-Schreier theorem, we know that $F_n\cap \phi(\overline{H})\cong F_{1+m(n-1)}$. Thus we have $\widehat{H}\cong \overline{H}\cong \phi(\overline{H})\cong \widehat{F_n\cap \phi(\overline{H})}\cong \widehat{F}_{1+m(n-1)}$.
\end{proof}

\begin{lemma}\label{lem: Hopfian}
If $\widehat{G} \cong \widehat{F}_n$ and $d(G)\leq n$. Then $G\cong F_n$.
\end{lemma}
\begin{proof}
Since $d(G) \leq n$, there exists a surjective homomorphism $\phi : F_n \twoheadrightarrow G$. Since $\widehat{G} \cong \widehat{F}_n$, \cite[Lemma 4.1]{BCR16} implies that $\phi$ must be an isomorphism, so $G \cong F_n$.
\end{proof}
\begin{prop}
Let $G$ be a finitely presented residually finite group such that $\widehat{G}\cong \widehat{F}_n$ $(n\geq 2)$. Then we have the following conditions:
\begin{enumerate}
    \item $G$ is acylindrically hyperbolic.
    \item $G$ splits as an HNN-extension of a finitely generated group $A$ with finitely generated associated subgroups $C,D$ and a stable letter $t$.
    \item $[A:C]=[A:D]=\infty$.
    \item $d(G)\geq n$ and $d(A)\geq n-1$. Moreover, if $G \not\cong F_n$, then $d(G)\geq n+1$ and $d(A)\geq n$.
\end{enumerate}
\end{prop}

\begin{proof}
First, by \cite[Corollary 3.2.17]{Wilkes24}, we know that the first $\ell_2$-Betti number is profinite invariant among finitely presented residually finite groups. Since $\widehat{G}\cong \widehat{F}_n$, then $b_1^{(2)}(G)=b_1^{(2)}(F_n)=n-1$. In addition, we have $G^{ab}\cong F_n^{ab}\cong \Z^n$, so $G$ surjects onto $\Z$. By \cite{Osin15}, we know that $G$ splits as an HNN extension of a finitely generated group $A$ with finitely generated associated subgroups $C, D$ such that $C\neq A\neq D$. Moreover, $C$ is not $s$-normal in $G$, i.e. there exists a $g\in G$ such that $|gCg^{-1}\cap C|<\infty$. Consequently, $G$ is acylindrically hyperbolic. This proves (1) and (2).

Write $G$ as the HNN-extension $G=\langle A, t\ | \ tCt^{-1}=D\rangle$. Since $G^{ab}\cong \Z^{n}$, then $d(G)\geq n$. This implies that $d(A)\geq d(G)-1\geq n-1$. If, in addition, $G\not\cong F_n$, by Lemma \ref{lem: Hopfian}, we know that $d(G)\geq n+1$, and therefore $d(A)\geq n$. This proves (4).

Let $\psi: G\twoheadrightarrow \Z$ be an epimorphism given by $A\mapsto 0$ and $t\mapsto 1$. For each $m\geq 1$, define $G_m=\psi^{-1}(m\Z)$. Since $\psi$ is surjective, we have $[G:G_m]=m$. By Lemma \ref{lem: finite index subgroup}, we know that $\widehat{G}_m\cong \widehat{F}_{1+m(n-1)}$. For every prime $p$, by the universal property of profinite completions, we have 
$$\mbox{Hom}(G_m,\F_p)
\cong \mbox{Hom}(\widehat{G}_m,\F_p)
\cong \mbox{Hom}(\widehat{F}_{1+m(n-1)},\F_p)
\cong \mbox{Hom}(F_{1+m(n-1)},\F_p)
\cong \F_p^{1+m(n-1)}$$
This shows that 
$\dim_{\F_p} \mbox{Hom}(G_m, \F_p)=1+m(n-1)$. Suppose that, for contradiction, that $[A:C]=q<\infty$. Let $p$ be a prime such  that $p\nmid q$. For $0\leq i<m$, let $A_i=t^iAt^{-i}\leq G
_m$. Then we have $G_m=\langle A_0, A_1, \dots, A_{m-1}, t^m\rangle$. Consider the map $\Phi : \mbox{Hom}(G_m, \F_p)\to \mbox{Hom}(A, \F_p)\times \F_p$ that is given by $\phi\mapsto (\phi|_A, \phi(t^m))$. We first claim that $\Phi$ is injective. If not, there exists a nonzero map $\phi\in \mbox{Hom}(G_m,\F_p)$ such that $\phi|_{A}=0$ and $\phi(t^m)=0$. For $0\leq i<m-1$, set $C_i=t^{i+1}Ct^{-(i+1)}=t^iDt^{-i}\leq A_i\cap A_{i+1}$. Then $[A_{i+1}:C_i]=[A:C]=q$. If $\phi|_{A_i}=0$, then $\phi|_{C_i}=0$. This implies that $\phi|_{A_{i+1}}=0$ because any nonzero homomorphism $A_{i+1} \to \F_p$ vanishing on $C_i$ would have a kernel of index $p$ containing $C_i$, forcing $p\mid q$. By induction on $i$, we have $\phi=0$ contradicting $\phi$ is nonzero. Therefore,$\Phi$ is injective. Consequently, we have
$$\dim_{\F_p} \mbox{Hom}(G_m, \F_p)\leq \dim_{\F_p} (\mbox{Hom}(A, \F_p)\times \F_p)=\dim_{\F_p} \mbox{Hom}(A, \F_p)+1\leq d(A)+1$$
In particular, we have $m(n-1)\leq d(A)$. Let $m=d(A)+1$. Since $n\geq 2$, then we have $m(n-1)\geq d(A)+1> d(A)$, which is a contradiction. Thus, we have $[A:C]=\infty$. Interchanging $t$ by $t^{-1}$ shows that $[A:D]=\infty$. This proves (3).
\end{proof}

\section{Profinite rigidity across ranks}\label{section: ranks}
In this section, we study profinite rigidity in different ranks. We first show how rigidity in one rank implies rigidity in smaller ranks, then consider groups with higher-rank free profinite completions and prescribed free product decompositions.
\begin{prop}\label{prop: lower rank}
Assume that $F_n$ is profinitely rigid. Then $F_m$ is profinitely rigid for all $m\leq n$. 
\end{prop}
\begin{proof}
Let $G$ be a finitely generated residually finite group such that $\widehat{G}\cong \widehat{F}_m$. If $m=n$, this follows immediately from the assumption. Suppose that $m<n$. Let $s=n-m$, and let $K=G\ast F_s$. $K$ is a finitely generated residually finite group. Notice that profinite completions respect free products by their universal property (see \cite[Corollary 8.3.5]{Wilkes24}). Therefore, $\widehat{K}\cong \widehat{G}\amalg \widehat{F}_s\cong \widehat{F}_m\amalg \widehat{F}_s\cong \widehat{F}_n$. Since $F_n$ is profinitely rigid, we have $K\cong F_n$. Since $G$ embeds into $K$, then $G$ is isomorphic to a subgroup of $F_n$. By the Nielsen–Schreier theorem, we know that $G\cong F_r$. Abelianizing $K$ we obtain $\Z^n\cong K^{ab}\cong G^{ab}\oplus F_s^{ab}\cong \Z^r\oplus \Z^s$. This shows that $r=m$ and hence $G\cong F_m$.
\end{proof}

The following theorem gives a practical criterion for determining
whether two finitely generated groups have isomorphic profinite
completions. It reduces the comparison to counting homomorphisms
from each group to every finite target. Our main application of
this criterion is in the proof of Proposition \ref{prop: higher rank}.

\begin{thm}\cite[Theorem 6.3]{Reggio22}\label{thm: counting homomorphism}
Let $G$ and $H$ be finitely generated groups. Then $\widehat{G} \cong \widehat{H}$ if and only if 
$$|\mbox{Hom}(\widehat{G}, Q)| = |\mbox{Hom}(\widehat{H}, Q)|$$
for every finite group $Q$.
\end{thm}

\begin{prop}\label{prop: higher rank}
Assume that $F_n$ is profinitely rigid. Let $G$ be a finitely generated residually finite group such that $\widehat{G} \cong \widehat{F_r}$ for $r > n$. Suppose that $G$ satisfies either:
\begin{enumerate}
    \item $G \cong H \ast F_{r-n}$ for some group $H$; 
    \item $G \cong H\ast H\ast \dots \ast H$ is a free product of $m$ copies of $H$, where $r=mk$ and $k\leq n$;
    \item $G \cong H_1 \ast H_2 \ast \dots \ast H_s$, where each $H_i$ is generated by $m_i$ elements and $\sum_{i=1}^s m_i \leq r$.
\end{enumerate}
Then $G \cong F_r$.
\end{prop}
\begin{proof}

Case (1): Suppose that $G\cong H\ast F_{r-n}$. Then we have the free profinite decomposition $\widehat{G}= \widehat{H}\amalg \widehat{F}_{r-n}$. For any finite group $Q$, by the definition of free profinite product and the universal property of profinite completion, we have a natural bijection
$$\mbox{Hom}(\widehat{G}, Q) \cong \mbox{Hom}(\widehat{H}, Q) \times \mbox{Hom}(\widehat{F}_{r-n}, Q)$$
Since $\widehat{G} \cong \widehat{F}_r$, by taking cardinalities, we have
$$|Q|^r = |\mbox{Hom}(\widehat{F}_r, Q)|= |\mbox{Hom}(\widehat{H}, Q)| \cdot |\mbox{Hom}(\widehat{F}_{r-n}, Q)| = |\mbox{Hom}(\widehat{H}, Q)| \cdot |Q|^{r-n}$$
This implies that $|\mbox{Hom}(\widehat{H}, Q)| = |Q|^n = |\mbox{Hom}(\widehat{F}_n, Q)|$. It follows from Theorem $\ref{thm: counting homomorphism}$ that $\widehat{H}\cong \widehat{F}_n$. Since $F_n$ is profinitely rigid, then $H\cong F_n$ and hence $G\cong F_n\ast F_{r-n}\cong F_r$.

Case (2): Suppose that $r = mk$ with $k \leq n$ and $G \cong H\ast H\ast \dots \ast H$ is a free product of $m$ copies of $H$. Then $\widehat{G} \cong \widehat{H} \amalg \widehat{H} \amalg \dots \amalg \widehat{H}$ is a free profinite product of $m$ copies of $\widehat{H}$. Moreover, for any finite group $Q$, we have $\mbox{Hom}(\widehat{G}, Q) \cong \mbox{Hom}(\widehat{H}, Q)^m$. Since $\widehat{G}\cong \widehat{F}_r$ and $r=mk$, by taking cardinalities, we have 
$$(|Q|^k)^m = |Q|^{mk} = |Q|^r = |\mbox{Hom}(\widehat{F}_r, Q)| = |\mbox{Hom}(\widehat{H}, Q)|^m$$
Taking the unique positive $m$-th root yields $|\mbox{Hom}(\widehat{H}, Q)|=|Q|^k=|\mbox{Hom}(\widehat{F}_k, Q)|$. It follows from Theorem \ref{thm: counting homomorphism} that $\widehat{H}\cong \widehat{F}_k$. Since $F_n$ is profinitely rigid and $k\leq n$, by Proposition \ref{prop: lower rank}, $F_k$ is profinitely rigid. Therefore $H\cong F_k$ and hence $G\cong F_k\ast F_k\ast \dots \ast F_k\cong F_r$.

Case (3): Suppose $G \cong H_1 \ast H_2 \ast \dots \ast H_s$, where each $H_i$ is generated by $m_i$ elements and $\sum_{i=1}^s m_i \le r$. The union of the chosen generating sets of the $H_i$ generates $G$. Hence $d(G)\leq \sum_{i=1}^{s}m_i\leq r$. Since $\widehat G\cong\widehat{F}_r$, by Lemma \ref{lem: Hopfian}, we have $G\cong F_r$.
\end{proof}

\section{Doubles of free groups}\label{section: double}

Let $F$ be a free group of finite rank $m$, and fix an isomorphism
$\phi: F\to F'$ onto a second copy. (Throughout this section, we write $F'$ for the second copy of $F$ in a double to avoid ambiguity with $\overline{F}$, which may
denote the closure of $F$). Let $H\leq F$ be a finitely generated subgroup and let $H'=\phi(H)$. By Nielsen–Schreier theorem, both $H$ and $H'$ are free of finite rank $r$.
The \textit{double of $F$ along $H$} is the free amalgamated product $D=F\ast_{H=H'} F'$ that identifies each $h\in H$
with $\phi(h)\in H'$.

The goal of this section is to prove Theorem \ref{thm: B}.

\subsection{The probabilistic method}

\begin{defn}
Let $F$ be a free group of finite rank. A finitely generated subgroup
$H\leq F$ is \textit{measure preserving} if, for every finite group
$Q$, the restriction of a uniformly chosen homomorphism $F\to Q$
is uniformly distributed on $\operatorname{Hom}(H,Q)$.
\end{defn}

By the criterion of Puder and Parzanchevski \cite[Theorem~1.4]{PP15} (restated in terms of subgroup measures by Singh \cite[Proposition 2.5]{Singh26}),  $H$ is measure preserving if and only if it is a free factor of $F$. To apply this criterion, we adapt the proof strategy that Jaikin-Zapirain uses in his study of cyclic doubles and prosolvable rigidity \cite[Section 5.4]{JZ23}. We briefly recall this method here.

Let $D=F*_{H=H'}F'$ be the double, where $F$ has rank $m$
and $H$ has rank $r$. For a finite group $Q$ of order $q$, write
$Z=\mbox{Hom}(H,Q)$ and let $\mu_Z$ be the probability measure on $Z$ obtained by restricting a uniformly chosen homomorphism $F\to Q$. Since $F'$ (resp. $H'$) is a copy of $F$ (resp. $H$), restriction from $F'$ induces the same measure $\mu_Z$. A homomorphism $D\to Q$ corresponds to a pair of homomorphisms
from the two copies of $F$ that agree on $H$. Counting these pairs
by their common restriction and applying the Cauchy-Schwarz inequality gives
$$\frac{|\operatorname{Hom}(D,Q)|}{q^{2m}}=\sum_{\gamma\in Z}\mu_Z(\gamma)^2\geq \frac{1}{|Z|}=q^{-r}$$
with equality precisely when $\mu_Z$ is uniform.

In \cite[Section 5.4]{JZ23}, Jaikin-Zapirain considers the cyclic
case $H=\langle w\rangle$, with $w\ne 1$, and assumes that
$D$ has a free prosolvable completion. Since $w$ is not trivial, this prosolvable completion has rank
$2m-1$, so $|\mbox{Hom}(D,Q)|=q^{2m-1}$ for every
finite solvable group $Q$ of order $q$. Equality in the Cauchy-Schwarz inequality then holds. Assuming \cite[Conjecture 6]{JZ23}, he deduces that $w$ is primitive in
$F$, and hence that $D$ is free.

In Theorem \ref{thm: B}(1), $H$ may have any finite rank $r$. The hypothesis $\widehat{D}\cong\widehat{F}_n$
forces that $|\mbox{Hom}(D,Q)|=q^n$ for every finite group $Q$. The cohomology argument in Lemma \ref{lem: n=2m-r} shows that $n=2m-r$. This implies that equality in the Cauchy-Schwarz inequality holds for every finite group $Q$, and hence $H$ is measure preserving. It follows from the Puder-Parzanchevski criterion above that $H$ is a free factor of $F$, and that $D$ is free of rank $n$.

For Theorem \ref{thm: B} (2), we use compatible pairs with $Q=\F_2$. The retraction $\psi: D\to F$ described in Lemma \ref{lem: efficiency of doubles} gives an $m$-dimensional subspace $\psi^{\ast}(H^1(F,\F_2))$ of $H^1(D,\F_2)$ on which the cup product vanishes. Since $D$ and $S=\pi_1(\Sigma)$ are good, the isomorphism
$\widehat{D}\cong\widehat{S}$ identifies the cup product on $H^1(D,\F_2)$ with that of the surface $\Sigma$. By Poincaré duality, this cup product is nondegenerate and $\dim_{\F_2} H^1(D,\F_2)\geq 2m$. On the other hand, counting compatible pairs as in the proof of part (1) gives $\dim_{\F_2}H^1(D, \F_2)\leq 2m$. Together with the reverse inequality from duality, this gives equality, so every pair is compatible. The Mayer-Vietoris sequence, as in the proof of Lemma \ref{lem: n=2m-r}, then shows that $H$ is infinite cyclic. Finally, Wilton's argument for cyclic doubles now gives $D\cong S$ \cite[proof of Corollary~4]{Wilton21}.


\subsection{Cohomology of the doubles}
\begin{lemma}\label{lem: efficiency of doubles}
The free amalgamated product decomposition of $D$ is efficient.
\end{lemma}

\begin{proof}
First, we note that the double of a residually finite group along a separable subgroup is residually finite (see \cite[Lemma 2]{Wise99}). Since every finitely generated subgroup of a free group is separable, we know that $D$ is residually finite.

Next, let $\phi:F\to F'$ be the chosen isomorphism identifying $F$ with its second copy, so that $H'=\phi(H)$ and the amalgamation identifies $h$ with $\phi(h)$ for every $h\in H$. Consider the two homomorphisms $\mbox{id}_F: F\to F$ and $\phi^{-1}: F'\to F$, they agree on the amalgamated subgroup $H$, i.e. $\mbox{id}_F(h)=h=\phi^{-1}(\phi(h)), \forall h\in H$. The pushout diagram for the free amalgamated product gives a unique homomorphism $\psi: D\to F$ satisfying $\psi|_{F}=\mbox{id}_F$ and $\psi|_{F'}=\phi^{-1}$. This implies that $\psi$ is a retraction onto $F$. Let $\psi'=\phi\circ\psi:D \to F'$ be the composition of homomorphisms. For any $s\in F'$, we have $\psi'(s)=\phi(\phi^{-1}(s))=s$. This shows that $\psi'$ is a retraction onto $F'$. By \cite[Proposition 3.4.22]{Wilkes24}, both $F$ and $F'$ are separable in $D$.

Finally, by Hall's theorem (see \cite[Theorem 3.3.6]{Wilkes24}), there exists a finite index subgroup $U\leq_f F$ such that $H$ is a free factor of $U$, i.e. $U=H\ast A$ for some subgroup $A\leq F$. Let $V=\psi^{-1}(U)$. Since $\psi$ is surjective, we have $[D:V]=[F:U]<\infty$. Moreover, $H\leq V$ because $\psi(H)=H\leq U$. Let $s: U\to H$ be the free factor retraction given by $h\mapsto h, \forall h\in H$ and $a\mapsto 1, \forall a\in A$, and let $r=s\circ \psi|_{V}: V\to H$ be the composition of homomorphisms. For every $h\in H$, we have $r(h)=s(\psi(h))=s(h)=h$. This shows that $r$ is a retraction onto $H$. Therefore, $H\leq_{vr} D$. By \cite[Lemma 2.2]{Min21}, $H$ is separable in $D$. For any finite index subgroup $K\leq_f H$, let $V_K=r^{-1}(K)\leq V$. Then $[D:V_K]=[D:V][V:V_K]=[D:V][H:K]<\infty$. Moreover, we have $H\cap V_K=K$. This shows that $D$ induces the full profinite topology on $H$. It follows from Proposition \ref{prop: vertex full topology} that $D$ induces the full profinite topology on both $F$ and $F'$. This completes the proof.
\end{proof}

\begin{cor}\label{cor: good}
$D$ is good.
\end{cor}
\begin{proof}
This follows directly by Lemma \ref{lem: efficiency of doubles} and \cite[Proposition 4.3]{HP10}.
\end{proof}

\begin{lemma}\label{lem: n=2m-r}
If $\widehat{D}\cong \widehat{F}_n$, then $n=2m-r$.   
\end{lemma}
\begin{proof}
Fix a prime $p$ and equip the field $\F_p$ with trivial action. First, since both $D$ and $F_n$ are good, then we have 
$$H^1(D, \F_p)\cong H^1(\widehat{D},\F_p)\cong \mbox{Hom}(\widehat{D},\F_p)\cong \mbox{Hom}(\widehat{F}_n,\F_p)\cong \mbox{Hom}(F_n,\F_p)\cong \F_p^n$$ 
This shows that $\dim_{\F_p}H^1(D,\F_p)=n$. Next, by goodness again and \cite[Example 5.3.6]{Wilkes24}, we have
$$H^2(D,\F_p)\cong H^2(\widehat{D},\F_p)\cong H^2(\widehat{F}_n,\F_p)\cong H^2(F_n,\F_p)=0$$ Thus, we can obtain the Mayer-Vietoris sequence for profinite groups by applying efficiency of $D$ and \cite[Theorem 8.4.1]{Wilkes24} as follows
\begin{center}
\begin{tikzcd}
  0 \rar   & H^0(D,\F_p) \rar & H^0(F,\F_p)\oplus H^0(F',\F_p) \rar & H^0(H,\F_p)
          \ar[out=0, in=180, looseness=2, overlay]{dll}   & \\
        & H^1(D,\F_p)  \rar & H^1(F,\F_p)\oplus H^1(F',\F_p) \rar & H^1(H,\F_p) \rar & 0
\end{tikzcd}   
\end{center}
Substituting the computation above, we can obtain the following finite exact sequence
$$0\to \F_p\to \F_p^2\to \F_p\to \F_p^n\to \F_p^{2m}\to \F_p^r\to 0$$ 
The rank-nullity theorem allows us to take the alternating sum of dimensions and yields the following $1-2+1-n+2m-r=0$. This implies that $n=2m-r$.
\end{proof}

\subsection{Proof of the double theorem}
\begin{proof}[Proof of Theorem \ref{thm: B}(1)]
Let $Q$ be a finite group and let $q=|Q|$. Let
$$X=\mbox{Hom}(F,Q),\qquad
Y=\mbox{Hom}(F',Q),\qquad
Z=\mbox{Hom}(H,Q)$$
Since $F$ is a free group of rank $m$, a homomorphism in $X$ is determined by where it sends the generators. This shows that $|X|=q^m$. In addition, we have $|Y|=q^m$ and $|Z|=q^r$. Fix an isomorphism $\phi:F\to F'$ identifying $F$ with its second copy, so that $H'=\phi(H)$. Define a function $f: X\to Z$ given by $f(\alpha)=\alpha|_{H}$ and a function $g:Y\to Z$ given by $g(\beta)=\beta\circ \phi|_{H}$. Let $\mu_X$ (resp. $\mu_Y$) be the uniform probability measure defined on $X$ (resp. $Y$). First, the bijection $X\to Y$ given by
$\alpha\mapsto\alpha\circ\phi^{-1}$ maps $f^{-1}(\gamma)$ onto $g^{-1}(\gamma)$ for every $\gamma\in Z$, since
$$g(\alpha\circ\phi^{-1})
=(\alpha\circ\phi^{-1})\circ\phi|_H
=\alpha|_H=f(\alpha).$$
Since $\mu_X$ and $\mu_Y$ are uniform and $|X|=|Y|=q^m$, we have
$$\sum_{\alpha:\,f(\alpha)=\gamma}\mu_X(\alpha)=\frac{|f^{-1}(\gamma)|}{q^m}=\frac{|g^{-1}(\gamma)|}{q^m}=\sum_{\beta:\,g(\beta)=\gamma}\mu_Y(\beta)$$
for every $\gamma\in Z$. Thus, the common value defines a probability measure $\mu_Z$ on $Z$ given by 
$$\mu_Z(\gamma)=\frac{|f^{-1}(\gamma)|}{q^m}=\frac{|g^{-1}(\gamma)|}{q^m}, \ \forall \gamma \in Z$$
Let $P=\{(\alpha,\beta)\in X\times Y\ |\  f(\alpha)=g(\beta)\}$ be the set of all compatible pairs. We notice that, by the pushout diagram for the free amalgamated product, we have $|P|=|\mbox{Hom}(D, Q)|$.

Fix $\gamma\in Z=\mbox{Hom}(H,Q)$. By definition of $\mu_Z$, there are exactly $q^m\mu_Z(\gamma)$ homomorphisms $\alpha : F\to Q$ that
restrict to $\gamma$. Since $\alpha\mapsto\alpha\circ\phi^{-1}$ identifies $f^{-1}(\gamma)$ with $g^{-1}(\gamma)$, there are equally many choices of $\beta\colon F'\to Q$ with $(\beta\circ\phi)|_H=\gamma$. Thus, there are exactly $(q^m\mu_Z(\gamma))^2$ compatible pairs with common restriction $\gamma$. Since every pair in $P$ has a unique common restriction, we have that
$$|P|=\sum_{\gamma\in Z}\bigl(q^m\mu_Z(\gamma)\bigr)^2=q^{2m}\sum_{\gamma\in Z}\mu_Z(\gamma)^2$$

Since $\mu_Z$ is a probability measure, Cauchy-Schwarz inequality gives
$$1=\left(\sum_{\gamma\in Z}1\cdot\mu_Z(\gamma)\right)^2\leq\left(\sum_{\gamma\in Z}1^2\right)\left(\sum_{\gamma\in Z}\mu_Z(\gamma)^2\right)=|Z|\sum_{\gamma\in Z}\mu_Z(\gamma)^2$$
Thus, we have $\sum_{\gamma\in Z}\mu_Z(\gamma)^2\geq 1/|Z|$, with equality precisely when all the values $\mu_Z(\gamma)$ are equal.

Next, we claim that the equality holds. Recall that $\widehat{D}\cong\widehat{F}_n$. By the universal property of profinite completion, we have that
$$|P|=|\mbox{Hom}(D,Q)|=|\mbox{Hom}(\widehat{D},Q)|=|\mbox{Hom}(\widehat{F}_n,Q)|=|\mbox{Hom}(F_n,Q)|=q^n$$
By Lemma \ref{lem: n=2m-r}, we have $n=2m-r$. Therefore
$$\sum_{\gamma\in Z}\mu_Z(\gamma)^2=\frac{|P|}{q^{2m}}=q^{n-2m}=\frac{1}{q^r}=\frac{1}{|Z|}$$
Equality therefore holds in the Cauchy-Schwarz, so $\mu_Z$ is constant
on $Z$. In particular, we have
$\mu_Z(\gamma)=\frac{1}{q^r}$ for every $\gamma\in\mbox{Hom}(H,Q)$.
Since $\mu_Z$ is exactly the probability distribution of the restriction $\alpha|_H$, it is uniformly distributed in $\mbox{Hom}(H,Q)$. Thus, we have $H$ is measure preserving. By \cite[Theorem 1.4]{PP15}, we have $H$ is a free factor of $F$.

Finally, choose a free factor $A$ of $F$ complementary to $H$ so that $F=H\ast A$. Then we have $F'=H'\ast \phi(A)$ and $\mbox{rank}(A)=\mbox{rank}(\phi(A))=m-r$. Thus, we have
$$D=F\ast_{H=H'} F'=(H\ast A)\ast_{H=H'} (H'\ast \phi(A))\cong H\ast A\ast \phi(A)\cong F_{r+2(m-r)}=F_n$$
\end{proof}


\begin{proof}[Proof of Theorem \ref{thm: B}(2)]
Let $\Sigma$ be a closed hyperbolic surface, and let $S=\pi_1(\Sigma)$. Equip $\F_2$ with the trivial action. The group $D$ is good by Corollary \ref{cor: good}.
For $S$, goodness in the orientable case follows from \cite[Exercise 7.3(i)]{Wilkes24}. The nonorientable case follows by passing to the orientation double cover, since goodness is invariant under finite extension \cite[Proposition 7.3.4]{Wilkes24}. Thus, we have that 
$$H^n(D, \F_2)\cong H^n(\widehat{D}, \F_2)\cong H^n(\widehat{S}, \F_2)\cong H^n(S, \F_2)\cong H^n(\Sigma,\F_2)$$
where the final isomorphism holds because $\Sigma$ is aspherical. Since every closed surface is $\F_2$-orientable, we have $H^1(D,\F_2)=\F_2^{b}$ where $b=\dim_{\F_2}(H^1(D, \F_2))$, and $H^2(D,\F_2)=\F_2$. Let $\psi:D\to F$ be the retraction constructed in the proof of Lemma \ref{lem: efficiency of doubles}. Since $\psi|_F=\mathrm{id}_F$, the map
$\psi^{\ast}: H^1(F, \F_2)\to H^1(D,\F_2)$ is injective. Denote $V=H^1(D,\F_2)$ and $W=\psi^{\ast}(H^1(F,\F_2))$. Then we have $\dim_{\F_2} V=b$ and $\dim_{\F_2}W=m$. For $\zeta,\xi\in H^1(F,\F_2)$, since the cup product is natural with respect to group homomorphisms \cite[last paragraph of Section 5.3.2]{Wilkes24}, we have
$$\psi^{\ast} \zeta \smile \psi^{\ast}\xi=\psi^{\ast}(\zeta\smile\xi)=0$$
because $H^2(F,\F_2)=0$. This shows that $W\subseteq W^\perp$, where 
$$W^\perp=\{v\in V\mid w\smile v=0 \text{ for every } w\in W\}$$

By \cite[Proposition 3.38]{Hatcher02}, the cup product pairing on $\Sigma$ is nonsingular. By naturality again, the isomorphisms $H^n(D, \F_2)\cong H^n(\Sigma, \F_2)$ above preserve cup products. Thus the pairing on $V$ is also nonsingular and thus identifies $V$ with its dual $V^*$. Since $W\subseteq V$ is a subspace, we have a restriction map $V\cong V^*\to W^*$ that is surjective. Moreover, its kernel is $W^\perp$ by definition. Thus, we have $\dim W^{\perp}=\dim V-\dim W^*=\dim V-\dim W$. Since $W\subseteq W^\perp$, we have $m=\dim W\leq\dim W^\perp=b-m$. This shows that $2m\leq b$. 

For the reverse inequality, apply the compatible pair argument with $Q=\F_2$. Since the action on $\F_2$ is trivial, we have $H^1(D, \F_2)=\mbox{Hom}(D,\F_2)$. The universal property of the double therefore gives
$$2^{b}=|\mbox{Hom}(D,\F_2)|=|P|\leq |\mbox{Hom}(F,\F_2)|\cdot |\mbox{Hom}(F',\F_2)|=2^{2m}$$
where $P$ is the set of compatible pairs. Hence $b\leq 2m$, and consequently $2m=b$. This equality shows that every pair is compatible. In particular, pairing any $\alpha: F\to \F_2$ with the zero homomorphism on $F'$ gives $\alpha|_H=0$. Likewise, every homomorphism $F'\to \F_2$ vanishes on $H'$.

Now consider the Mayer-Vietoris sequence of the double as in the proof of Lemma \ref{lem: n=2m-r},
$$H^1(F, \F_2)\oplus H^1(F',\F_2)\longrightarrow H^1(H, \F_2)\longrightarrow H^2(D,\F_2) \longrightarrow H^2(F, \F_2)\oplus H^2(F',\F_2)$$
The first map is the difference of the two restriction maps, i.e. $(\alpha,\beta)\longmapsto \alpha|_H-(\beta\circ\phi)|_H$. Both restrictions vanish by the previous argument. The last term is zero because $F$ and $F'$ are free. Exactness therefore gives $H^1(H, \F_2)\cong H^2(D, \F_2)\cong \F_2$. Since $H$ is free, its rank equals $\dim_{\F_2} H^1(H, \F_2)=1$. Thus $H=\langle w\rangle$ for some nontrivial $w\in F$. It follows that $D$ is a cyclic double of $F$. Since it is profinitely isomorphic to a closed hyperbolic surface group $S$, by \cite[proof of Corollary 4]{Wilton21}, we have $D\cong S$.
\end{proof}

\section{Boundaries of virtually compact special groups}\label{section: VCS and one-relator group}
A topological space is \textit{planar} if it admits a topological embedding into $S^2$. In particular, a word-hyperbolic group $G$ has \textit{planar boundary} if its Gromov boundary $\partial G$ embeds in $S^2$. Planarity of the boundary is invariant under quasi-isometry and passes to quasiconvex subgroups, whose boundaries embed in the ambient boundary. For example, a convex cocompact Kleinian group has planar boundary because its Gromov boundary is homeomorphic to
its limit set in $S^2$. See \cite{KW22} for further background.

In this section, we let $G$ be a virtually compact special group with $\widehat G\cong\widehat{F}_n$. Note that $G$ is residually finite since every virtually compact special group has a finite index subgroup that embeds in a right-angled Artin group, which is residually finite, and hence $G$ itself is residually finite. By Corollary \ref{cor: no HNN}, $G$ contains no subgroup isomorphic to $\Z^2$, since $\Z^2$ is a trivial
ascending HNN-extension of $\Z$. It follows from \cite[Corollary 1.2]{Genevois21} that $G$ is hyperbolic.

We first rule out quasiconvex closed surface subgroups. We then use cyclic hierarchies to show that $\partial G$ is nonplanar when $\mbox{cd}_{\Z}(G)=2$. As an application, we obtain nonplanarity for finitely generated, residually finite, nonfree, one-relator groups with free profinite completion.

\subsection{Quasiconvex subgroups}
\begin{prop}\label{prop: quasiconvex subgroup}
Let $G$ be a virtually compact special group such that $\widehat{G} \cong \widehat{F}_n$. If $H$ is a quasiconvex subgroup of $G$, then the natural map $\widehat{H}\to \widehat{G}$ is injective, and $H^q(H,M)=0$ for every $q\geq 2$ and every finite $H$-module $M$.
\end{prop}
\begin{proof}
Since $H$ is quasiconvex in $G$, every finite-index subgroup $H_1 \leq_f H$ is quasiconvex in $G$, and hence separable in $G$ by \cite[Theorem 1.3]{HW08}. It follows from \cite[Lemma 2.7]{BCR16} that $G$ induces the full profinite topology on $H$, so natural map $\overline{H}\to \widehat{H}$ is an isomorphism and hence $\widehat{H}\hookrightarrow \widehat{G}$.

Next, since $H$ is quasiconvex in $G$, $H$ is hyperbolic and virtually compact special by \cite[Corollary 7.8]{HW08}, and hence good by \cite[Theorem 9]{KW16}. Since $\widehat{H}$ embeds as a closed subgroup of $\widehat{G}$, monotonicity of $\mbox{cd}_p$ gives
$$\mbox{cd}_p(\widehat{H})\leq \mbox{cd}_p(\widehat{G})
=\mbox{cd}_p(\widehat{F}_n)
=1$$
for every prime $p$.

Let $M$ be a finite $H$-module. Since $\mbox{Aut}(M)$ is finite, the action of $H$ on $M$ extends continuously to $\widehat{H}$.
By goodness of $H$ and the $p$-primary decomposition of $M$, for every $q\geq 2$ we have
$$H^q(H,M)\cong H^q(\widehat H,M)\cong \bigoplus_{p\ \text{prime}} H^q(\widehat{H},M_p)=0$$
Indeed, each $M_p$ is $p$-primary and
$\mbox{cd}_p(\widehat H)\leq 1$.
\end{proof}

\begin{cor}\label{cor: no surface group}
Let $G$ be a virtually compact special group such that $\widehat{G}\cong \widehat{F}_n$. Then $G$ contains no quasiconvex subgroup isomorphic to $\pi_1(S)$ for a closed hyperbolic surface $S$.   
\end{cor}
\begin{proof}
Suppose that $H \leq G$ is quasiconvex and $H \cong \pi_1(S)$ for a closed hyperbolic surface $S$, then $\widehat{H} \to \widehat{G}$ would be injective by Proposition \ref{prop: quasiconvex subgroup}, which contradicts \cite[Corollary 4.10]{BCR16} since $\widehat{G} \cong \widehat{F}_n$.
\end{proof}

\subsection{Cyclic hierarchy and boundary} 
\begin{defn}
A \textit{cyclic hierarchy} for a group $H$ is a rooted tree of groups $\mathcal{H}$ , with $H$ at the root, such that the descendants of a group $L\in \mathcal{H}$ are the vertex groups of a nontrivial finite graph of groups decomposition  of $L$ over cyclic subgroups. A group $L\in \mathcal{H}$ is \textit{terminal} if $L$ has no descendants.
\end{defn}

Let $G$ be a torsion-free hyperbolic group. By \cite[Theorem 2.9]{LT17}, $G$ has a finite cyclic hierarchy such that terminal groups are either cyclic or have no cyclic splitting.

\begin{rmk}
There is a natural hierarchy of (relatively) hyperbolic groups, known as the \textit{slender JSJ hierarchy}, defined in \cite{LT17} by using the JSJ decomposition of the group (see Section \ref{subsection: JSJ} for details). It can be constructed recursively as follows: starting with $G$, one takes a slender JSJ decomposition of each applicable nonslender group $P$, passes to its vertex groups, and repeats. For a torsion-free hyperbolic group, every slender subgroup is trivial or infinite cyclic. Consequently, every splitting used in such a JSJ hierarchy is a cyclic splitting. However, a cyclic hierarchy allows more general choices: its decompositions need not be JSJ decompositions. The feature we need is that each terminal group is either cyclic or admits no nontrivial absolute splitting over the trivial group or an infinite cyclic group. Therefore, we choose to work with the finite exhaustive cyclic hierarchies, rather than the JSJ hierarchy.
\end{rmk}

\begin{thm}\label{thm: Menger curve}
Let $G$ be a virtually compact special group such that $\widehat{G}\cong \widehat{F}_n$ and $\mbox{cd}_{\Z}(G)\leq 2$. Let $\mathcal{H}$ be any cyclic hierarchy of $G$ such that every noncyclic terminal group admits no nontrivial cyclic splitting. Then every noncyclic terminal group $L$ of $\mathcal{H}$ is a non-elementary, one-ended hyperbolic group whose Gromov boundary is homeomorphic to the Menger curve.
\end{thm}
\begin{proof}
First, by \cite[Theorem 2.9]{LT17}, $G$ admits a finite hierarchy over cyclic subgroups (including the trivial subgroup) such that every terminal group is either cyclic or admits no nontrivial cyclic splitting. Let $L$ be a noncyclic terminal group of $\mathcal{H}$, and let $G=G_0 \geq G_1 \geq \dots \geq G_k = L$  be a branch terminating at $L$.

Next, by \cite[Theorem 1.1]{JZ23}, $G$ is residually-$p$ for every prime $p$, and hence $G$ is torsion-free. Since cyclic subgroups of hyperbolic groups are quasiconvex, applying \cite[Proposition 1.2]{Bow98} inductively along the hierarchy $G=G_0 \geq G_1 \geq \dots \geq G_k = L$ shows that $L$ is quasiconvex in $G$, and hence $L$ is a torsion-free hyperbolic group. Moreover, since $L$ is noncyclic and torsion-free, it is infinite and not virtually cyclic. Since $L$ admits no nontrivial splitting over the trivial group, Stallings' theorem on ends of groups implies that $L$ is one-ended. Thus $L$ is non-elementary and one-ended.

By subgroup monotonicity of the cohomological dimension, we have $\mbox{cd}_{\Z}(L)\leq \mbox{cd}_{\Z}(G)\leq 2$. 
If $\mbox{cd}_{\Z}(L)=1$, by Stallings-Swan theorem (see \cite{Stallings68} and \cite{Swan69}), $L$ is free, contradicting that $L$ is one-ended. Thus, $\mbox{cd}_{\Z}(L)=2$. By \cite[Corollary 1.4(d)]{BM91}, we know that $\dim \partial L=\mbox{cd}_{\Z}(L)-1=1$. Since $L$ is one-ended, torsion-free, and admits no nontrivial cyclic splitting, by \cite[Theorem 4]{KK00}, we know that $\partial L$ is either a Menger curve, a Sierpiński carpet or homeomorphic to $S^1$. If $\partial L$ were homeomorphic to $S^1$, then $L$ would map onto a Schwartz triangle group $\Delta$ with a finite kernel. However, since $L$ is torsion-free, this would give $L \cong \Delta$, contradicting the fact that $\Delta$ has nontrivial torsion. Therefore, $\partial L$ is not homeomorphic to $S^1$. If $\partial L$ were homeomorphic to the Sierpiński carpet, then by \cite[Theorem 5]{KK00}, the stabilizer $P\leq L$ of a peripheral circle is quasiconvex and virtually cocompact Fuchsian, so $P$ would contain a finite-index subgroup $S\leq _f P$ isomorphic to the fundamental group of a closed orientable hyperbolic surface. By transitivity of quasiconvexity, $S$ would be quasiconvex in $G$, contradicting Corollary \ref{cor: no surface group}. Therefore, $\partial L$ must be homeomorphic to the Menger curve.
\end{proof}

\begin{cor}\label{cor: nonplanar VCS}
Let $G$ be a virtually compact special group
such that $\widehat{G}\cong \widehat{F}_n$ and $\mbox{cd}_{\Z}(G)=2$. Then $\partial G$ is nonplanar.
\end{cor}
\begin{proof}
By \cite[Theorem 1.1]{JZ23}, $G$ is residually-$p$ for every prime $p$, and hence $G$ is torsion-free. Choose the finite hierarchy as in \cite[Theorem 2.9]{LT17}. Suppose that every terminal group were cyclic. Then every terminal group would belong to $\mathcal{H}_{ab}$. Since $\mathcal{H}_{ab}$ is closed under free amalgamated products and HNN-extensions over cyclic subgroups, moving back up the hierarchy would give $G\in\mathcal{H}_{ab}$. By \cite[Corollary 1]{Mor24}, this implies that $G\cong F_n$, contradicting $\mbox{cd}_{\Z}(G)=2$. Thus the cyclic hierarchy must have a noncyclic terminal group $L$. By Theorem \ref{thm: Menger curve}, $\partial L$ is homeomorphic to a Menger curve. Since $L$ is quasiconvex in $G$, $\partial L$ embeds in $\partial G$, so $\partial G$ is nonplanar.
\end{proof}

\begin{cor}
Let $G$ be a virtually compact special group such that $\widehat{G}\cong \widehat{F}_n$. If $\partial G$ is planar, then $G\cong F_n$.
\end{cor}
\begin{proof}
If $\partial G$ embeds into $S^2$, then we have $\dim\partial G\leq 2$. Suppose first that $\dim\partial G=2$. As in \cite[proof of Proposition 6.3]{KW22}, the interior of $\partial G$ in $S^2$ contains an open 2-disk $D$. Since $G$ acts on $\partial G$ with dense orbits, the translates of $D$ cover $\partial G$. Each translate is an embedded open disk and hence is open in $S^2$. Thus $\partial G$ is open in $S^2$. It is also closed, since $\partial G$ is compact. As $S^2$ is connected and $\partial G$ is nonempty, we have $\partial G=S^2$. Since $G$ is torsion-free, \cite[Corollary 1.3(c)]{BM91} implies that $G$ is a Poincar\'e duality group of dimension three. In particular, $H^3(G,\F_2)\cong \F_2$. On the other hand, applying Proposition \ref{prop: quasiconvex subgroup} to the quasiconvex subgroup $G$ itself gives $H^3(G,\F_2)=0$. This contradiction
rules out $\dim\partial G=2$. We therefore have $\dim\partial G\leq 1$. By \cite[Corollary 1.4(d)]{BM91}, we have $\mbox{cd}_{\Z}(G)=1+\dim\partial G\leq 2$. If $\mbox{cd}_{\Z}(G)=2$, Corollary \ref{cor: nonplanar VCS} gives that $\partial G$ is nonplanar, again a contradiction. Hence
$\mbox{cd}_{\Z}(G)\leq 1$, and the Stallings-Swan theorem implies that $G$ is free, i.e. $G\cong F_r$. Since $\widehat{G}\cong\widehat{F}_n$, by Theorem \ref{thm: counting homomorphism}, we have that $r=n$ and $G\cong F_n$.

Conversely, if $G\cong F_n$, then $\partial G$ is a Cantor set for $n\geq 2$, and hence is planar.
\end{proof}

\subsection{One-relator groups}
We apply the preceding nonplanarity criterion to one-relator groups.

\begin{prop}\label{prop: one-relator}
Let $G$ be a residually finite, one-relator group such that $\widehat{G}\cong \widehat{F}_n$. Then $G$ is hyperbolic, virtually compact special and good. Suppose that $G$ is non-free, then the following hold:
\begin{enumerate}
    \item $d(G)=n+1$ and $\mbox{cd}_{\Z}(G)=2$.
    \item $\partial G$ is nonplanar.
\end{enumerate}
\end{prop}
\begin{proof}
Since $\widehat{G}\cong \widehat{F}_n$, by \cite[Corollary 10.5]{Mor24}, $G$ is hyperbolic and virtually compact special.  Goodness follows from \cite[Proposition 3.2]{WZ17}.

By Lemma \ref{lem: Hopfian}, we know that $d(G)\geq n+1$. Write $G=\langle x_1,\dots,x_m\mid r\rangle$, and let $e_i$ be the exponent sum of $x_i$ in $r$. Since $\Z^n \cong G^{ab}\cong \Z^m/\langle(e_1,\dots,e_m)\rangle$. If the vector $(e_1,\dots e_m)=0$, then $m=n$. If it is nonzero, then $m=n+1$. This shows that $d(G)\leq m\leq n+1$. Consequently, we have $d(G)=m=n+1$. Since $G$ is residually-$p$ for every prime $p$, it is torsion-free. By \cite[Corollary 11.2]{Lyndon50}, we know that $\mbox{cd}_{\Z}(G)\leq 2$. Since $G$ is non-free, Stallings-Swan theorem gives us $\mbox{cd}_{\Z}(G)=2$.

(2) follows directly from Corollary \ref{cor: nonplanar VCS}.
\end{proof}

\begin{ex}\label{ex: double}
We present an example of a finitely generated residually finite one-relator group $D$ such that $\partial D$ is planar. Let $F=F(a,b)$ and $w=b^{-1}a^2ba^{-3}$. Consider the double
$$D=F*_{\langle w\rangle}\overline F
 =\langle a,b,x,y\mid b^{-1}a^2ba^{-3}=y^{-1}x^2yx^{-3}\rangle$$
The exponent vector of $w$ is $(-1,0)$, so $w$ is not a proper power in $F$. The relation $w\overline w^{-1}$ has exponent vector $(-1,0,1,0)$ in $(F*\overline F)^{ab}$, so it is not a proper power in $(F*\overline F)^{ab}$.
Since the two vertex groups are free,
\cite[Theorem 1.1]{JZM24} implies that $D$ is parafree. Moreover, its abelianization is $\Z^4/\langle(-1,0,1,0)\rangle\cong \Z^3$. So the parafree rank is three. By \cite[Proposition 2.1]{JZM24}, it is residually finite. By \cite[Theorem 7.2, Corollary 7.4]{Linton25}, $D$ has negative immersions, and hence $D$ is hyperbolic.

The quotient of $F$ by the normal closure of $w$ is the noncyclic Baumslag-Solitar group $\mbox{BS}(2,3)$, so $w$ is not primitive in $F$. Since $F$ has rank two, a proper nontrivial free factor of $F$ is cyclic and generated by a primitive element. Since $w$ is not a proper power, it follows that $w$ is not
conjugate into a proper free factor. Hence $D$ is one-ended by the criterion in \cite[Section 4.3]{KW22}.

By \cite[Theorem 21]{GW10}, the word $w$ is virtually geometric. This means that there exists a finite index subgroup $H\leq_f D$ such that $H$ is the fundamental group of a compact 3-manifold  $M$ with boundary. In the construction of \cite[Section 6, proof of Lemma 20]{GW10},
$M$ is obtained by gluing two handlebodies along $\pi_1$-injective annuli. Hence $M$ is irreducible and has nonempty boundary. Since $H$ is one-ended, the boundary of
$M$ is incompressible. Hyperbolicity of $H$ implies that $M$ is atoroidal and has no torus boundary components. Thus, by Thurston's hyperbolization theorem, $H$ is a convex cocompact Kleinian group. Its Gromov boundary is homeomorphic to its limit set in $S^2$. Since $H$ has finite index in $D$, we have $\partial D\cong\partial H$. Thus $\partial D$ is planar.

Since $D$ is a non-free double of free groups, Theorem \ref{thm: B} shows that $D$ is not profinitely isomorphic to any free group. This also follows from
Proposition \ref{prop: one-relator}, since $D$ is a non-free one-relator group
whose Gromov boundary is planar.
\end{ex}
\section{The rank two case}\label{section: rank two}
In this section, we restrict our attention to the case where $\widehat{G}\cong \widehat{F}_2$.
\subsection{Ends of groups} 
The results in this subsection appear to be well-known, but we include proofs here because we could not find a reference for them in the literature.
\begin{prop}\label{prop: Grushko}
Let $p$ be a prime, and let $G$ be a finitely generated, torsion-free, residually-$p$ group. Let
$G=G_1\ast G_2\ast ...\ast G_k\ast F_r$ be the Grushko decomposition of $G$, where $F_r$ is a free group of rank $r\geq 0$ and each $G_i$ is nontrivial, freely indecomposable, and not infinite cyclic. Then each $G_i$ is one-ended and satisfies $d(G_i^{\widehat{p}}) \geq 2$, and $$d(G^{\widehat{p}}) = \sum_{i=1}^k d(G_i^{\widehat{p}}) + r \geq 2k + r$$
\end{prop} 

\begin{proof}
Notice that pro-$p$ completions respect free products. Therefore, from the Grushko decomposition of $G$, we have the following free pro-$p$ product decomposition
$G^{\widehat{p}}= G_1^{\widehat{p}} \amalg G_2^{\widehat{p}} \amalg ...\amalg G_k^{\widehat{p}} \amalg F_r^{\widehat{p}}$. Since $G$ is residually-$p$, each $G_i$ is residually-$p$. In particular, we have $G_i\hookrightarrow G_i^{\widehat{p}}$ and $G_i^{\widehat{p}}\neq 1$. Notice that, for a pro-$p$ group $\Gamma$, the minimal number of its topological generators satisfies $d(\Gamma)=\dim_{\F_p}H^1(\Gamma, \F_p)=\dim_{\F_p}\mbox{Hom}(\Gamma,\F_p)$ where $\F_p$ is the finite field with $p$ elements. By the universal property of a free pro-$p$ product, a continuous homomorphism $\Gamma\rightarrow \F_p $ is uniquely specified by independently choosing continuous homomorphisms from every factor. Therefore, we have 
$$\mbox{Hom}(G^{\widehat{p}},\F_p)\cong \bigoplus_{i=1}^k \mbox{Hom}(G_i^{\widehat{p}},\F_p)\bigoplus \mbox{Hom}(F_r^{\widehat{p}},\F_p)$$
This implies that $$d(G^{\widehat{p}})=\sum_{i=1}^k d(G_i^{\widehat{p}})+r$$
Since $G_i^{\widehat{p}}\neq 1$ and $G_i\hookrightarrow G_i^{\widehat{p}}$, we have $d(G_i^{\widehat{p}})\geq 1$. If $d(G_i^{\widehat{p}})= 1$, then each $G_i^{\widehat{p}}$ is procyclic, and hence abelian. Since $G_i\hookrightarrow G_i^{\widehat{p}}$, $G_i$ is also abelian. This shows that $G_i\cong \Z^{m_i}$ for some $m_i\geq 1$. Consequently, we have $G_i^{\widehat{p}}\cong \Z_p^{m_i}$. Since $d(\Z_p^{m_i})=m_i$, we have $m_i=1$ and $G_i\cong \Z$, which contradicts the Grushko decomposition of $G$. Thus, we have $d(G_i^{\widehat{p}})\geq 2$ for all $1 \leq i \leq k$. Moreover, we have $$d(G^{\widehat{p}})=\sum_{i=1}^k d(G_i^{\widehat{p}})+r\geq 2k+r$$
Finally, since each $G_i$ is finitely generated, torsion-free, freely indecomposable, and not isomorphic to $\Z$, by Stallings' theorem on ends of finitely generated groups, we know that each $G_i$ is one-ended.
\end{proof}

\begin{cor}\label{cor: one end}
Let $G$ be a finitely generated, parafree group of rank two. Then either $G\cong F_2$ or $G$ is one-ended.
\end{cor}
\begin{proof}
By \cite[Proposition 2.1]{JZM24}, $G$ is residually-$p$ for every
prime $p$, and $G^{\widehat{p}}$ is a free pro-$p$ group of rank two. In
particular, $G$ is torsion-free. Fix a prime $p$. Then
$d(G^{\widehat{p}})=2$. Let $G=G_1\ast G_2\ast ...\ast G_k\ast F_r$ be the Grushko decomposition of $G$. By Proposition \ref{prop: Grushko}, each $G_i$ is one-ended and we have 
$2=d(G^{\widehat{p}})=\sum_{i=1}^k d(G_i^{\widehat{p}})+r$. There are two cases: if $k=0$, then $r=2$ and $G\cong F_2$. The remaining case is $k=1$ and $r=0$. In this case, $G\cong G_1$ and hence $G$ is one-ended.
\end{proof}

\subsection{JSJ decomposition}\label{subsection: JSJ}

Let $G$ be a torsion-free, one-ended hyperbolic group. We recall the cyclic JSJ decomposition in the framework of \cite{GL15} and \cite{GL17}.

A \textit{cyclic $G$-tree} is a minimal simplicial tree equipped with a $G$-action without inversions and with cyclic edge stabilizers. A subgroup is \textit{elliptic} if it fixes a point, and \textit{universally elliptic} if it is elliptic in every cyclic $G$-tree. 

Given two cyclic $G$-trees $T,T'$, one says that $T$ is \textit{elliptic with respect to $T'$} if every edge stabilizer of $T$ fixes a point in $T'$, and \textit{universally elliptic} if it is elliptic with respect to any other cyclic $G$-tree.

A tree $T$ \textit{dominates} another tree $T'$ if every vertex stabilizer of $T$ is elliptic in $T'$, equivalently, if there exists a $G$-equivariant map $T\to T'$. A \textit{JSJ tree} is a universally elliptic cyclic $G$-tree that dominates every universally elliptic cyclic $G$-tree. Its quotient graph of groups is called a \textit{JSJ decomposition of $G$}.

When $G$ is one-ended hyperbolic, there is a canonical JSJ tree $T_{\mathrm{can}}$ of $G$, and there are three possibilities for the vertices $v\in T_{\mathrm{can}}$:
\begin{enumerate}
    \item \textit{rigid}: $G_v$ is non-elementary and universally elliptic.
    \item \textit{flexible quadratically hanging}:  $G_v$ is non-elementary and not universally elliptic. Then it is a flexible QH vertex. 
    \item \textit{elementary}: $G_v$ is a maximal cyclic subgroup.
\end{enumerate}
The JSJ tree has a $G$-invariant bipartition $V(T_{\mathrm{can}})=V_0\sqcup V_1$, where $V_0$ consists of the non-elementary vertices and $V_1$ of the elementary vertices. Every edge joins the two types. Consequently, the quotient graph
$\Gamma_{\mathrm{can}}=T_{\mathrm{can}}/G$ is also bipartite.

\begin{rmk}
For $v\in V(\Gamma_{\mathrm{can}})$, choose a lift $\widetilde v\in T_{\mathrm{can}}$ and write $G_v=\operatorname{Stab}_G(\widetilde v)$.
We call $v$, or its vertex group $G_v$, \textit{rigid, flexible QH, or elementary} when the chosen lift has the corresponding type. This is independent of the lift: any other lift is $g\widetilde v$ and $
\operatorname{Stab}_G(g\widetilde v)=gG_vg^{-1}$. Conjugation carries the incident edge groups to those at the new lift, preserving the relevant type.
\end{rmk}

\begin{lemma}\label{lem: JSJ of G}
Let $G$ be a non-free, hyperbolic, parafree group
of rank two. Then its canonical JSJ decomposition satisfies the following:
\begin{enumerate}
    \item There is a unique noncyclic vertex $G_{v_0}$ such that $r_{ab}(G_{v_0})=2$.
    \item $b_1(\Gamma_{\mathrm{can}})\leq 1$.
\end{enumerate}
\end{lemma}
\begin{proof}
Since $G$ is parafree of rank two, we have $G^{ab}\cong \Z^2$. By Corollary \ref{cor: one end}, we know that $G$ is one-ended. Moreover, by \cite[Corollary 1.4]{JZM24}, all the vertex groups in the JSJ decomposition of $G$ are parafree, and the rank of the abelianization of $G$ satisfies 
$$r_{ab}(G)=\sum_{v\in V(\Gamma_{\mathrm{can}})}r_{ab}(G_v)-\sum_{e\in E^{+}(\Gamma_{\mathrm{can}})} r_{ab}(G_e)+1-\chi(\Gamma_{\mathrm{can}})$$
where $\chi(\Gamma_{\mathrm{can}})=|V(\Gamma_{\mathrm{can}})|-|E^{+}(\Gamma_{\mathrm{can}})|$ and $E^{+}(\Gamma_{\mathrm{can}})$ is the set of geometric edges in $\Gamma_{\mathrm{can}}$. Since $G^{ab}\cong \Z^2$ and $G_e\cong \Z$, we have
$$1=\sum_{v\in V(\Gamma_{\mathrm{can}})}(r_{ab}(G_v)-1)$$
Since each vertex group is parafree, the rank of its abelianization is at least 1. Thus, there is exactly one vertex group $G_{v_0}$ that has $r_{ab}(G_{v_0})=2$, while other vertex groups have $r_{ab}(G_v)=1$.  Consequently, we have $G_v\cong \Z$ for $v\neq v_0$. This proves (1).

Let $F_k$ be a free group of rank $k=b_1(\Gamma_{\mathrm{can}})$. There is an epimorphism $q: G\twoheadrightarrow F_k$ given by quotienting the normal closure of the elliptic subgroups. Fix a prime $p$. By \cite[Proposition 2.1]{JZM24}, $G$ is residually-$p$ and
$G^{\widehat{p}}$ is a free pro-$p$ group of rank two. The map $q$ induces an epimorphism $\widehat{q}_p:G^{\widehat{p}}\twoheadrightarrow F_k^{\widehat{p}}$. Since $G^{\widehat{p}}\cong F_2^{\widehat{p}}$, the epimorphism $\widehat{q}_p$ gives an epimorphism $F_2^{\widehat{p}}\twoheadrightarrow F_k^{\widehat{p}}$. Since $d(F_k^{\widehat{p}})=k$, this forces $k\leq2$. Now suppose that $k=2$. Then we have an epimorphism $F_2^{\widehat{p}}\twoheadrightarrow F_2^{\widehat{p}}$. Since a finitely generated profinite group is Hopfian,
this map must be an isomorphism. However, $G$ is residually-$p$,
so we may identify $G$ with its image in $G^{\widehat{p}}$. Since $q$ kills every vertex group, we have $1\neq G_{v_0}\leq\ker(\widehat {q}_p)$,
contradicting the injectivity of $\widehat{q}_p$.
Thus $k\neq2$, and hence $k\leq1$. This proves (2).
\end{proof}

\begin{rmk}
We note that the canonical cyclic JSJ tree $T_{\mathrm{can}}$ defined by Guirardel and Levitt coincides with Bowditch’s JSJ tree defined in \cite{Bow98}. Bowditch constructs this tree from the boundary $\partial G$, while Guirardel and Levitt obtain it as the tree of cylinders of the cyclic JSJ deformation space. 

Guirardel and Levitt also defines a canonical \textit{$Z_{max}$-splitting} of $G$ over $Z_{max}$ subgroups (see \cite[Section 7]{GL15} and \cite[Section 9.5]{GL17} for details), that is every edge group is a maximal infinite cyclic subgroup of $G$. Applying the rank calculation and the pro-$p$ argument in the proof of Lemma \ref{lem: JSJ of G} to this splitting gives a unique noncyclic vertex group and first Betti number at most one. By maximality, every edge incident to a cyclic vertex maps onto that vertex group. We may therefore collapse a maximal subtree toward the noncyclic vertex, leaving one noncyclic vertex and at most one loop. If a loop remains, let $R$ be the unique noncyclic vertex, it gives an HNN-decomposition of $G$:
$$G=\langle R,t\mid tct^{-1}=\phi(c),\ c\in C\rangle$$
where $C,D\leq R$ are maximal infinite cyclic subgroups and $\phi: C\to D$ is an isomorphism.
\end{rmk}

\begin{thm}\label{thm: Out}
Let $G$ be a non-free, hyperbolic, parafree group of rank two. Then $Out(G)$ is virtually cyclic.
\end{thm}
\begin{proof}
Since $G$ is not free, by Corollary \ref{cor: one end}, $G$ is one-ended hyperbolic. By Lemma \ref{lem: JSJ of G}, $G_{v_0}$ is the unique noncyclic parafree vertex group in the canonical JSJ decomposition of $G$, and
$G_{v_0}^{ab}\cong\Z^2$, and $b_1(\Gamma_{\mathrm{can}})\leq1$. Applying \cite[Theorem 4.3]{GL15} with empty peripheral structure
gives a finite index subgroup $O\leq\mbox{Out}(G)$ and an exact sequence
$$1\longrightarrow\mathcal{T} \longrightarrow O \longrightarrow M\longrightarrow 1$$
where $\mathcal{T}$ is the group generated
by Dehn twists along the edges of the JSJ decomposition. Moreover, as in the proof of \cite[Corollary~4.4]{GL15}, we know that
$$\mathcal{T}
\cong \prod_{v\text{ cyclic}} G_v^{\,\deg(v)-1}\cong \Z^{\sum_{v \text{ cyclic}}(\deg(v)-1)}$$
Let $c$ be the number of cyclic vertices and $e$ the number of unoriented edges of $\Gamma_{\mathrm{can}}$. Since $\Gamma_{\mathrm{can}}$ is bipartite and has exactly one noncyclic vertex, we have
$$\sum_{v \text{ cyclic}}(\deg(v)-1)=e-c=e-(c+1)+1=b_1(\Gamma_{\mathrm{can}})$$
Thus $\mathcal{T}\cong\Z^{b_1(\Gamma_{\mathrm{can}})}$. Now there are two separate cases:

Case 1. If $G_{v_0}$ is rigid, there are no flexible vertices in the JSJ decomposition, then $M=1$ and hence $O\cong \mathcal{T}$. Since either $b_1(\Gamma_{\mathrm{can}})=0$ or $b_1(\Gamma_{\mathrm{can}})=1$. The first case gives us $Out(G)$ is finite, which is virtually finite cyclic, and the second case gives us $Out(G)$ is virtually infinite cyclic. This proves the result.
    
Case 2. If $G_{v_0}$ is flexible QH, since $G$ is torsion-free, $G_{v_0}\cong\pi_1(\Sigma)$ for a compact hyperbolic surface $\Sigma$, possibly nonorientable, and $M\cong MCG^{0}(\Sigma)$ is the group of isotopy classes of self-homeomorphisms of $\Sigma$ carrying each boundary component to itself and preserving its orientation. The isotopies preserve each boundary component setwise. We note that $\Sigma$ cannot be closed: a closed orientable hyperbolic surface has abelianization $\Z^{2g}$ with genus $g\geq2$, while a closed nonorientable hyperbolic surface has abelianization $\Z^{g'-1}\oplus\Z/2\Z$ with genus $g'\geq3$. Neither is isomorphic to $G_{v_0}^{ab}\cong\Z^2$. Consequently, $\Sigma$ has nonempty boundary and $\pi_1(\Sigma)\cong F_2$. Let $b\geq1$ be the number of boundary components. If $\Sigma$ is orientable of genus $g$, then $2g+b=3$; if $\Sigma$ is nonorientable of genus $g'$, then $g'+b=3$. Therefore, $\Sigma$ is either a once-punctured torus, a once-punctured Klein bottle, a pair of pants, or a twice-punctured projective plane. For a pair of pants or a twice-punctured projective plane, the relevant mapping class group is finite \cite[Remark~9.32]{GL17}. Hence $\mathcal{T}$ has finite index in $O$, and the result follows from $b_1(\Gamma_{\mathrm{can}})\leq1$. It remains to consider the two surfaces with one boundary component. In the canonical tree of cylinders, the incident edge orbits at a QH vertex correspond to its boundary components, and their images are the full boundary subgroups \cite[Section 3.3]{GL15}. Thus $\deg(v_0)=1$. Since $\Gamma_{\mathrm{can}}$ is connected and bipartite with no other noncyclic vertex, it consists of one edge joining $v_0$ to a cyclic vertex. In particular, $b_1(\Gamma_{\mathrm{can}})=0$ and $\mathcal{T}=1$. If $\Sigma$ is a once-punctured torus, the resulting amalgamated product has a presentation
$$G=\langle a,b,c\mid[a,b]=c^m\rangle$$
for some nonzero integer $m$. Its abelianization is $G^{ab}\cong
\Z^2\oplus(\Z/|m|\Z)$.
Since $G^{ab}\cong\Z^2$, we have $|m|=1$.
Eliminating $c$ then gives $G\cong F_2$, contrary to our assumption. Finally, if $\Sigma$ is a once-punctured Klein bottle,
its mapping class group is virtually cyclic \cite[Remark 9.32]{GL17}. Since $\mathcal{T}=1$, the exact sequence shows that $O$, and hence $\mbox{Out}(G)$, is virtually cyclic. This proves the result.
\end{proof}

\begin{cor}
Let $G$ be a residually finite, hyperbolic group such that $\widehat{G}\cong \widehat{F}_2$. Suppose that $G$ is not free. Then $Out(G)$ is virtually cyclic.
\end{cor}
\begin{proof}
Since $\widehat{G}\cong \widehat{F}_2$, by \cite[Theorem 1.1]{JZ23}, $G$ is parafree of rank two. Then the statement follows directly from Theorem \ref{thm: Out}.
\end{proof}
\subsection{The boundary in rank two}
\begin{thm}
Let $G$ be a residually finite, hyperbolic group with $\widehat G\cong\widehat F_2$ and $\mbox{cd}_{\Z}(G)\leq 2$. Let $\mathcal{H}$ be any cyclic hierarchy of $G$ such that every noncyclic terminal group admits no nontrivial cyclic splitting. Then every noncyclic terminal group $L$ of $\mathcal{H}$ is a non-elementary, one-ended hyperbolic group whose Gromov boundary is homeomorphic to the Menger curve.
\end{thm}
\begin{proof}
Fix a noncyclic terminal group $L$, and choose the branch $G=G_0\geq G_1\geq\cdots\geq G_k=L$ in the cyclic hierarchy $\mathcal{H}$. The proof of Theorem \ref{thm: Menger curve} through the exclusion of the circle boundary uses no virtual compact specialness and applies here. Thus $L$ is quasiconvex in $G$ and it is a torsion-free, non-elementary, one-ended hyperbolic group with $\mbox{cd}_{\Z}(L)=2$. Moreover, $\partial L$ is either a Menger curve or a Sierpiński carpet.

Suppose that $\partial L$ is a Sierpiński carpet. As in Lemma \ref{lem: JSJ of G}, $G$ is parafree of rank 2. At each step of the hierarchy, we may remove trivial vertices by collapsing incident non-loop edges, preserving all nontrivial vertex groups. By \cite[Corollary 1.4]{JZM24}, we know that $G$ is parafree of rank two and the rank of its abelianization satisfies
$$1=r_{ab}(G)-1=\sum_v(r_{ab}(G_v)-1)+c$$
where $c$ is the number of unoriented edges that have trivial edge groups. All terms on
the right are nonnegative. Since $G_1$ contains $L$, it is noncyclic. Thus $G_1$ is the unique noncyclic vertex group in the cyclic splitting of $G$ and $r_{ab}(G_1)=2$. Repeating this argument along the branch shows that each $G_i$, and in particular, $L$ is parafree of rank two. Since $L$ is finitely presented because it is hyperbolic, by \cite[Corollary 8.1]{BR15}, we know that $b_1^{(2)}(L)=1$.

Next, by \cite[Proposition 4.1]{JZ23}, we know that $G$ is RFRS. Since the RFRS property passes to subgroups, $L$ is also RFRS. Since $\mbox{cd}_{\Q}(L)\leq \mbox{cd}_{\Z}(L)\leq 2$, we have $b_n^{(2)}(L)=0$ for $n>2$. Since $L$ is infinite, we have $b_0^{(2)}(L)=0$. Thus, 
$\chi(L)=b_0^{(2)}(L)-b_1^{(2)}(L)+b_2^{(2)}(L)=-1+b_2^{(2)}(L)$. Since $\partial L$ is a Sierpiński carpet, by \cite[Corollary 12]{KK00}, we have $\chi(L)<0$. Moreover, since $L$ is torsion-free and hyperbolic, it admits a finite classifying space, and $\chi(L)$ is an integer. Thus, we must have $b_2^{(2)}(L)=0$. By \cite[Theorem A]{Fisher26}, we have $L$ is virtually $F\rtimes_{\phi} \Z$. We remark that, the subgroup $F\rtimes_{\phi} \Z$ is finitely generated but $F$ must be infinitely generated by Corollary \ref{cor: no HNN}. By \cite[Corollary 1.5]{Linton26}, $L$ is virtually compact special.

Finally, since $G$ is RFRS, each group $G_i$ in the branch is RFRS. By \cite[Corollary 1.3 and the following discussion]{JA26}, each $G_i$ has property (VRC). By Proposition \ref{prop: efficient hierarchy}, the cyclic splitting of each $G_i$ is efficient, and hence $\widehat{L}\hookrightarrow \widehat{G}$. Since $\partial L$ is a Sierpiński carpet, by \cite[Theorem 5]{KK00}, $L$ contains a quasiconvex closed hyperbolic surface subgroup $S$. Thus, by \cite[Theorem 9.3]{Mor24}, there exists a finite index subgroup $S'\leq_f S$ such that $S'$ is a virtual retract of $L$. Consequently, we have $\widehat{S'}\hookrightarrow \widehat{L}\hookrightarrow \widehat{G}$. This contradicts with $\widehat{G}\cong \widehat{F}_2$ by \cite[Corollary 4.10]{BCR16}. Thus, $\partial L$ must be a Menger curve.
\end{proof}

\begin{cor}\label{cor: nonplanar rank 2}
Let $G$ be a residually finite, hyperbolic group such that $\widehat{G}\cong \widehat{F}_2$ and $\mbox{cd}_{\Z}(G)=2$. Then $\partial G$ is nonplanar.  
\end{cor}
\begin{proof}
The proof is similar to Corollary \ref{cor: nonplanar VCS}.
\end{proof}

\begin{ex} The double $D$ from Example \ref{ex: double} gives an example of a residually finite hyperbolic group such that $\mbox{cd}_{\Z}(D)=2$ and $\partial D$ is planar. Since both vertex groups and the infinite cyclic edge group have integral cohomological dimension one, by \cite[Corollary 8.4.5]{Wilkes24}, we have $\mbox{cd}_{\Z}(D)\leq 2$. Since $D$ is nonfree,
the Stallings--Swan theorem gives
$\mbox{cd}_{\Z}(D)=2$.
\end{ex}

\bibliographystyle{alpha}
\bibliography{citations}

\end{document}